\documentclass[11pt, a4paper]{article}

\IfFileExists{marvosym.sty}{
    \usepackage{marvosym}
    \newcommand{\emailsymbol}{\Letter}
}{
    \newcommand{\emailsymbol}{\dagger}
}
\makeatletter
\def\@maketitle{%
  \newpage
  \null
  \vskip 1.5em
  \begin{flushleft}
    {\LARGE\bfseries \@title \par}
    \vskip 1em
    {\large \@author \par}
    \vskip 0.6em
    {\small \@date \par}
  \end{flushleft}
  \vskip 0.8em
}
\makeatother
\title{\textsc{On the Degeneration of the Uhlenbeck Regularity Scale in Generalized Seiberg–Witten Theory and Flat $\mathrm{Sp}(4,\mathbb{R})$-Connections}}
\author{\textbf{\textsc{Zhiyuan Liu}}\textsuperscript{1,\emailsymbol}}
\date{}
\usepackage[
  left=2.5cm,      
  right=2.5cm,     
  top=2cm,       
  bottom=2cm,    
  footskip=1cm     
]{geometry}
\usepackage{placeins}
\usepackage{amsfonts}
\usepackage{amssymb}
\usepackage{amsmath,amscd}
\usepackage{bm}
\usepackage{slashed}
\usepackage{multirow}
\usepackage{makecell}
\usepackage{mathrsfs} 
\usepackage{tikz-cd}  
\usepackage{tikz}
\usetikzlibrary{decorations.pathreplacing}
\usetikzlibrary{3d, calc, fadings}
\usepackage{extarrows} 
\newcommand{\R}{{\mathbb R}}
\newcommand{\C}{{\mathbb C}}
\newcommand{\Z}{{\mathbb Z}}
\newcommand{\h}{{\mathbb H}}

\newcommand{\U}{{\mathrm{U}}}

\usepackage{indentfirst} 
\usepackage{sectsty}
\usepackage{fancyhdr} 
\usepackage{graphicx} 
\graphicspath{{S-W}} 

\newcommand{\thinrule}{\noindent\rule{\linewidth}{0.1mm}}
\usepackage{caption} 
\usepackage{wrapfig} 
\usetikzlibrary{arrows.meta,calc}
\definecolor{stratumone}{HTML}{276B78}
\definecolor{stratumtwo}{HTML}{92556B}
\definecolor{planefill}{HTML}{F2F5F6}
\definecolor{quotientfill}{HTML}{F2F5F6}

\definecolor{sequence}{HTML}{BD762F}
\definecolor{linkcolour}{HTML}{4C5662}
\definecolor{cylinderfill}{HTML}{F7F9FA}
\definecolor{zerofill}{HTML}{E6EFF1}

\usepackage{epigraph} 
\usepackage{CormorantGaramond}
\usepackage{xcolor} 
\definecolor{OMESHICHA}{RGB}{55,107,109} 
\definecolor{ONANDOCHA}{RGB}{70,93,76} 
\definecolor{MIDORI}{RGB}{34,125,81} 
\definecolor{ULB}{RGB}{0,32,96} 
\definecolor{SHIRONERI}{RGB}{252,250,242}
\definecolor{USUAO}{RGB}{145, 180, 147}
\definecolor{SHIRONEZUMI}{RGB}{189,192,186}
\definecolor{TETSU}{RGB}{38,69,61}
\definecolor{TETSUONANDO}{RGB}{37,83,89}
\definecolor{SHINBASHI}{RGB}{0,137,167}
\definecolor{AI}{RGB}{13,86,97}
\definecolor{CHITOSEMIDORI}{RGB}{54,86,60}
\definecolor{KleinBlue}{RGB}{30, 50, 190} 
\usepackage{cite} 
\usepackage[title]{appendix} 
\usepackage{url} 
\usepackage[colorlinks, citecolor=KleinBlue, linkcolor=KleinBlue]{hyperref} 
\hypersetup{linkcolor=KleinBlue, urlcolor=KleinBlue} 
\color{ONANDOCHA} 
\chapterfont{\color{MIDORI}}
\pagecolor{SHIRONERI}
\sectionfont{\color{OMESHICHA}}
\usepackage[most]{tcolorbox} 
\usepackage{mdframed} 
\usepackage[shortlabels]{enumitem}
\usepackage{diagbox} 
\usepackage{hhline} 
\usepackage{backref}

\usepackage{tocloft}
\begin{document}
\newtheorem{theorem}{Theorem}[section]
\newtheorem{proposition}{Proposition}[section]
\newtheorem{example}{Example}[section]
\newtheorem{definition}{Definition}[section]
\newtheorem{corollary}{Corollary}[section]
\newtheorem{lemma}{Lemma}[section]
\newtheorem{remark}{Remark}[section]
\newtheorem{conjecture}{Conjecture}[section]
\maketitle

\noindent\thinrule

\begingroup
\renewcommand{\thefootnote}{\arabic{footnote}}
\footnotetext[1]{Department of Mathematics, Université Libre de Bruxelles.}

\endgroup

\begingroup
\renewcommand{\thefootnote}{\emailsymbol}
\footnotetext{e-mail: \texttt{zhiyuan.liu@ulb.be}}
\endgroup

\begin{flushleft}
\textbf{\textsc{Abstract}}\par
\vspace{0.4em}
We give an algebraic criterion on the curvature concentration in generalized Seiberg-Witten theory in dimension $3$.  We show that the curvature concentration only happens along a locus $Z$ where the spinors are approaching the irregular part of the zeros  of the corresponding hyperK\"{a}hler moment map $\mu$. We then study an example associated with harmonic flat
$\operatorname{Sp}(4,\mathbb R)$-connections. We classify the orbit-types
in $\mu^{-1}(0)$ and identify the associated hyperkähler quotient, as a stratified space, with the symmetric product of two $A_1$-type singular surfaces, namely $\operatorname{Sym}^2\bigl(\mathbb H/\{\pm1\}\bigr)$. Finally, taking $M=\Sigma\times S^1$ where $\Sigma$ is a genus $g\geqslant 2$ compact Riemann surface, we construct a sequence whose normalized spinors remain uniformly bounded away from zero while curvature concentrates along a link.

\vspace{1ex}

\noindent\textbf{AMS Classification Code.} 57R57, 58J05, 53D20.

\thinrule

\tableofcontents
\end{flushleft}

\noindent\thinrule

\newpage

\section{\textsc{Introduction \& Preliminaries}}\label{sec 1}

Motivated by constructing new topological invariants for low-dimensional manifolds, the notion of the \emph{generalized Seiberg-Witten equations} was introduced \cite{pidstrygach2004hyperkahler, taubes1999nonlinear}. For a closed Riemannian 3-manifold $(M,g)$, the main idea of the generalization is to replace the usual $\mathrm{Spin}^c$-bundle $\slashed{S}\otimes L$ by another vector bundle $\mathfrak{S}$ whose fiber is a hyperK\"ahler linear space $\mathbf{S}$; and the quadratic term $\mu$ is then replaced by the moment map associated to some compact group action. In particular, this generalization allows the structure group to be non-Abelian and the algebraic properties of $\mu$ also changes. We briefly recall the definition of this generalization in a simplified setting used in this paper (see \cite{doan2017deformation} for a more general setting). We introduce the following data \cite{doan2017deformation}: 
\begin{enumerate}[(1), itemsep=-1.5pt]
    \item A compact connected Lie group $G$, which will play the role as the structure group in the gauge theory. We also equip its Lie algebra $\mathfrak{g}$ with an adjoint-invariant inner product $\langle\cdot,\cdot\rangle_\mathfrak{g}$ so that we can identify $\mathfrak{g}^*$ with $\mathfrak{g}$.
    \item A principal $G-$bundle $P_G\longrightarrow M$. 
    \item A compact connected Lie group $H$, which will play the role as the \emph{flavor symmetry group}. We also pick a $H-$bundle together with a $H-$connection $(P_H,B)$.
\item A hyperK\"ahler linear space $\mathbf{S}$ which endows with a hyperK\"ahler action of $G$, and the action can be extended to $G\times H$. Let $\mu:\mathbf{S}\longrightarrow\mathrm{Im}\h\otimes\mathfrak{g}$ be the moment map. 
\item A spin structure $\mathfrak{s}$ on $M$ (viewed as a principal $\mathrm{Spin}(3)$-bundle), we hence obtained \emph{the generalized spin bundle}:
$$\mathfrak{S}=\left(\mathfrak{s}\times P_H\times P_G\right)\times_{\mathrm{Spin}(3)\times H\times G}\mathbf{S}.$$
\end{enumerate}
For a $G$-connection $A\in\mathscr{A}(P_G)$, together with the spin connection and the $H$-connection $B$, there is a Dirac operator $\slashed{D}_A:\Gamma(\mathfrak{S})\longrightarrow\Gamma(\mathfrak{S})$, and the generalized Seiberg-Witten equations for a pair $(A,\Psi)\in\mathscr{A}(P_G)\times\Gamma(\mathfrak{S})$ are:
\begin{equation}\label{eq gSW}
    \begin{cases}
        \slashed{D}_A\Psi=0\\
        F_A=\mu(\Psi).
    \end{cases}
\end{equation}
The last equality makes sense by identifying $\mathrm{Im}\mathbb{H}$ with $\bigwedge^2(\mathbb{R}^3)^*$. As a quick example, if we pick $G=\mathrm{U}(1)$, $\mathbf{S}=\h$ and $H$ trivial, then (\ref{eq gSW}) reduces to the classical Seiberg-Witten equations. We refer to \cite{doan2020counting,doan2017deformation,doan2019monopoles} for more interesting examples.

Unlike the classical case, the moment map $\mu$ may no longer be proper hence a priori bound on $\Psi$ cannot follow directly.  Consequently, the
moduli space of generalized Seiberg-Witten monopoles may be
non-compact.

To study the compactness problem of (\ref{eq gSW}), that is to study the limit behavior of a sequence of solutions $(A_n,\Psi_n)$, it is convenient to introduce  $\epsilon^{-1}=\|\Psi\|_{L^2}$ and $\Phi=\frac{\Psi}{\|\Psi\|_{L^2}}$, 
 then (\ref{eq gSW}) becomes
\begin{equation}\label{eq bSW}
\begin{cases}
    \slashed{D}_A\Phi=0\\
    \epsilon^2F_A=\mu(\Phi)\\
    \|\Phi\|_{L^2}^2=1.
    \end{cases}
\end{equation}
For a sequence of solutions $(A_n,\Phi_n,\epsilon_n)$ of (\ref{eq bSW}), the obstructions for the converges may occur when $\epsilon_n\longrightarrow0$. In this case, it is conjectured that the sequence of solutions converges to some solution of (\ref{eq bSW}) with $\epsilon=0$ away from a nowhere dense subset $Z\subset M$ \cite{doan2019monopoles}. Although it is extremely difficult to prove this compactness conjecture, one can see that this compactness problem is closely related to the \emph{Uhlenbeck regularity scale} \cite{uhlenbeck1982connections,uhlenbeck1982removable}. 

Fix a sufficiently small number $r_0>0$ and a solution $(A,\Phi,\epsilon)$ of (\ref{eq bSW}), the Uhlenbeck regularity scale is defined by
$$\rho_A(x)
:=
\sup\left\{
0<r\leqslant r_0
\ \middle|\
r\int_{B_r(x)}|F_A|^2<\Lambda
\right\}.$$
Here $\Lambda>0$ is called the \emph{Uhlenbeck constant} \cite{uhlenbeck1982connections, uhlenbeck1982removable} $\Lambda>0$, it is determined by the structure group $G$; $B_r(x)$ is a geodesic ball centered at $x\in M$ of radius $r$. 
A uniform positive lower bound for $\rho_A(x)$ therefore means
that the curvature remains below the Uhlenbeck threshold on a some
neighborhood of $x$.

 For a sequence of solutions $(A_n,\Phi_n,\epsilon_n)$ of (\ref{eq bSW}), we define the \emph{Uhlenbeck singular set}  \cite{walpuski2021compactness, haydys2015compactness} by
\begin{equation}\begin{aligned}\label{eq S}S:=\bigg\{x\in M\bigg|\liminf_{n\to\infty}\rho_{A_n}(x)=0\bigg\}.\end{aligned}\end{equation}
If $K$ is a compact subset of $M\setminus S$, then the regularity
scales $\rho_{A_n}$ admit a uniform positive lower bound on $K$ for
all sufficiently large $n$. Uhlenbeck's weak compactness theorem then
provides local Coulomb gauges in which the connections are bounded in
$W^{1,2}$-norm. Combined with elliptic estimates for the Dirac equation,
this yields local compactness for the monopoles on $M\setminus S$. At a point $x\in S$, on the other hand, the curvature energy $r\int_{B_r(x)}|F_{A_n}|^2$ crosses the Uhlenbeck threshold at arbitrarily small scales. In this sense, the curvature energy concentrates along $S$, and this concentration obstructs the direct application of Uhlenbeck compactness. Therefore, to understand the description of this set $S$ plays an important role in the compactness problems of generalized Seiberg-Witten theory. 

The purpose of the present paper is to establish a criteria on which kind of the points may cause the degeneration of $\rho_{A_n}(x)$, it turns out the 
phenomenon comes from the orbit types of the action of $G$ on
$\mu^{-1}(0)$.

To spell more details, note that if $\Phi$ solves (\ref{eq bSW}) with $\epsilon=0$,  then $\Phi(x)$ is taking values in the zeros $\mu^{-1}(0)$ of the hyperK\"ahler moment map. The elements in $\mu^{-1}(0)$ can be divided into two parts, namely the \emph{regular} and the \emph{irregular} ones. A vector $\Phi\in \mu^{-1}(0)$ is said to be regular if $(d\mu)_{\Phi}$ is surjective, it is called irregular if it is not regular. Equivalently (see Lemma \ref{lemma detector}), being irregular is equivalent to the stabilizer $G_\Phi$ has positive dimension. Denote the regular part by $\mathbf{S}^{reg}\cap\mu^{-1}(0)$ \footnote{for the sake of the non-emptiness of the regular part, we will always assume $\mathbf{S}^{reg}\cap\mu^{-1}(0)\neq\varnothing$.}. We construct an algebraic quantity (Definition \ref{Def algequant})   $P:\mathbf{S}\longrightarrow \mathbb{R}_{\geqslant 0}$ which plays the role as detector for the (ir)regular part in sense that $\Phi\in\mathbf{S}^{reg}\cap\mu^{-1}(0)$ if and only if $P(\Phi)\neq 0$ (see Lemma \ref{lemma detector}). The main result is the following:

\begin{theorem}\label{thm main}
Let $(A_n,\Phi_n,\epsilon_n)$ be a sequence of solutions of (\ref{eq bSW}) with $\limsup_{n\to\infty}\epsilon_n=0$. The \textbf{irregular locus} 
\begin{equation}\label{eq Z}Z:=\left\{x\in M\bigg|\forall r>0,\liminf_{n\to\infty}\bigg[\inf_{B_r(x)}P(\Phi_n)\bigg]=0\right\}\end{equation}
is closed and contains the Uhlenbeck singular set $S$.  
 
 Consequently, there exists a pair $(A_\infty,\Phi_\infty)\in\mathscr{A}(P_G|_{M\setminus Z})\times\Gamma(M\setminus Z;\mathfrak{S})$ which satisfies 
$$\slashed{D}_{A_\infty}\Phi_\infty=0\text{ and } \,\mu(\Phi_\infty)=0$$
such that after passing to some subsequence and up to some gauge transformations, $A_n$ converges weakly to $A_\infty$ in $W^{1,2}_{\mathrm{loc}}$-topology and $\Phi_n$ converges weakly to $\Phi_\infty$ in $W^{2,2}_{\mathrm{loc}}$-topology. 
\end{theorem}
 The proof is based on the property of $P$ (Remark \ref{lemma sigma}) and a compactness theorem developed by Walpuski and Zhang \cite{walpuski2021compactness}.

Comparing with some types of Seiberg--Witten equations whose compactness problems are well-understood, the \emph{2-spinors $\mathrm{U}(1)$-monopoles} for instance. The parameters in this example chose as 
$$G=\mathrm{U}(1),\,\, \mathbf{S}=\h\otimes_\C \C^2\,\, \text{and} \,\,H=\mathrm{SU}(2).$$
All points in $\mu^{-1}(0)\subset\mathbf{S}$ are regular except $0$ \cite{doan2019monopoles}.
 By a compactness theorem established in \cite{haydys2015compactness}, it turns out that the degeneration of the Uhlenbeck regularity scale of solutions $(A_n,\Phi_n,\epsilon_n)$ only occurs when $|\Phi_n|(x)$ is approaching $0$, that is the irregular part. A similar phenomenon was also observed in $\mathrm{ADHM}_{1,2}$-monopoles \cite{walpuski2021compactness}. Our result hence shows that the vanishing of the spinor norm is not the only possible source of the degeneration of the Uhlenbeck regularity scale, but also the change of the orbit types of the spinor. 

In order to show that the irregular locus $Z$ is an actual possibility which causes the degeneration of the Uhlenbeck regularity scale, it will be an  interesting  task to construct an example of generalized Seiberg-Witten equations such that 
\begin{enumerate}[(a), itemsep=-2pt]
    \item\label{cond(a)} the associated $\mu^{-1}(0)$ has non-trivial irregular parts, that is there exists some non-zero $\Phi\in\mu^{-1}(0)$ such that the stabilizer has postive dimensions $\dim G_\Phi>0$ but not the whole $G$. 
    \item\label{con (b)} there exists a sequence of solutions $(A_n,\Phi_n,\epsilon_n)$ such that $|\Phi_n|(x)$ never goes to $0$ but the Uhlenbeck regularity scale still degenerates along $Z$.  
\end{enumerate}  
In the example that we constructed in this paper, the hyperK\"ahler linear space is
$$\mathbf S=\operatorname{Hom}_{\mathbb C}\left(
\mathbb H,\,
\mathbb H\otimes_{\mathbb C}\operatorname{Sym}^2(\mathbb C^2)
\right),$$
the gauge group is
$G=\text{U}(2)$, and the flavor bundle $P_H$ and its connection $B$ are chose to be the spin bundle and the standard Levi-Civita connection. We show that the corresponding generalized Seiberg--Witten equations can be identified with the equations for harmonic flat
$\operatorname{Sp}(4,\mathbb R)$-connections on $M$ (see Proposition \ref{Prop 2}).

We also determine the complete orbit-type classification in $\mu^{-1}(0)$ (see Proposition \ref{thm Sp4 orbit types}), and identified the associated hyperK\"ahler quotient with (see Proposition \ref{prop hypred})
$$
\mathbf S{/\!\!/\!\!/}\mathrm{U}(2)\cong\operatorname{Sym}^2\left(\mathbb H/\mathbb Z_2\right)=(\h\times \h)/D_4.
$$
Our method is similar to the computation of $(\h\otimes_\R\mathfrak{g})/\!\!/\!\!/G$ that applied in \cite[Example A.2]{doan2017deformation}. This description also suggests that
the limiting objects for harmonic flat
$\operatorname{Sp}(4,\mathbb R)$-connections should be related to
unordered pairs of $\mathbb Z_2$-harmonic spinors, or to
$D_4$-\emph{harmonic double spinors} (see Conjecture \ref{conj B.2}). We leave the development of such a
limiting theory for future work.

To construct a sequence of solutions that satisfies \ref{con (b)}, we take $M=\Sigma\times S^1$, where $\Sigma$ is genus $g\geqslant 2$ compact Riemann surface. Starting from a family of
solutions of Hitchin's equations associated with a nonzero holomorphic quadratic differential $q\in H^0\left(\Sigma;K_\Sigma^{\otimes 2}\right)$ with simple zeros,
we construct a sequence of harmonic flat
$\operatorname{Sp}(4,\mathbb R)$-connections on $M$.
The construction combines the pull-back of the Hitchin
solutions with a parallel component in the $S^1$-direction.
After $L^2$-normalization, the resulting spinors satisfy
$$   \inf_n\inf_M|\Phi_n|>0,$$
whereas their Uhlenbeck regularity scales degenerate precisely along $S=Z=q^{-1}(0)\times S^1$, which is a link. Along this link, the limiting spinor lies in the  irregular part of $\mu^{-1}(0)$ whose stabilizers conjugat to $\U(1)\times\mathbb Z_2$ (see Proposition \ref{prop hitchin sequence}).

The paper is organized as follows. In \S \ref{sec 2.1}, we introduce two algebraic quantities $P$ and $\sigma$ and prove that they detect the irregular part of $\mu^{−1}(0)$. In \S \ref{sec 2.2}, we prove Theorem \ref{thm main} using the technique developed by Walpuski and Zhang. In \S \ref{sec 3}, we introduce the generalized Seiberg–Witten equations associated with harmonic flat $\mathrm{Sp}(4, \R)$-connections, determine the complete stratification of
their hyperK\"ahler quotient, and construct the sequence exhibiting Uhlenbeck degeneration
without vanishing of the spinor norm.

\subsection*{Acknowledgment} The author is supported by the China Scholarship Council (CSC). He is grateful to his PhD supervisor, Andriy Haydys, for introducing this topic and the valuable discussion. He would also like to thank Aleksander Doan for the   encouragement and helpful comments on the manuscript.

\section{\textsc{The Irregular Locus \& Uhlenbeck Regularity Scale}}
\subsection{An Algebraic Quantity}\label{sec 2.1}

Let $(\mathbf{S},\langle\cdot,\cdot\rangle_{\mathbf{S}}, I_1,I_2,I_3)$ be a hyperK\"ahler linear space, where $\langle\cdot,\cdot\rangle_{\mathbf{S}}$ is the real inner product,$I_i$'s are complex structures on $\mathbf{S}$. Let the Lie group $G$ and the inner product $\langle\cdot,\cdot\rangle_{\mathfrak{g}}$ be defined in \S \ref{sec 1}. 
Write the hyperK\"ahler moment map as
$$\mu=\mu_1\otimes i+\mu_2\otimes j+\mu_3\otimes k: \mathbf{S}\longrightarrow\mathrm{Im}\h\otimes\mathfrak{g}.$$
For a $\xi\in\mathfrak{g}$, let $\underline{\xi}$ be its fundamental vector field. By definition, the moment map $\mu$ satisfies
$$\langle\mu_\alpha(\Phi),\xi\rangle=-\frac{1}{2}\left\langle I_\alpha\underline{\xi}(\Phi),\Phi\right\rangle_{\mathbf{S}},\,\,\alpha=1,2,3.$$
Denote $\Gamma_\Phi:\mathrm{Im}\h\otimes\mathfrak{g}\longrightarrow \mathbf{S}$  the adjoint map of $(d\mu)_\Phi$. For each $$\Xi=\xi_1\otimes i+\xi_2\otimes j+\xi_3\otimes k\in\mathrm{Im}\h\otimes\mathfrak{g}$$ it computes as
$$\Gamma_\Phi(\Xi)=-\sum_{i=1}^3I_i\underline{\xi}_i(\Phi).$$
The moment map can therefore be re-written as $$\langle\mu(\Phi),\Xi\rangle_{\mathfrak{g}}=\frac{1}{2}\langle\Gamma_\Phi\Xi,\Phi\rangle_{\mathbf{S}}.$$
    In particular, if we pick $\Xi=\mu(\Phi)$, then
    \begin{equation}\label{eq algemu}|\mu(\Phi)|^2=\frac{1}{2}\langle\Gamma_\Phi\mu(\Phi),\Phi\rangle_{\mathbf{S}}.\end{equation}

\begin{definition}\label{Def algequant}
    For $\Phi\in\mathbf{S}$, define the following quantities
$$P(\Phi):=\det\Big(\Gamma_\Phi^*\Gamma_\Phi\Big)\,\,\text{and}\,\,\sigma(\Phi):=\inf_{|\Xi|=1}\Big|\Gamma_{\Phi}\Xi\Big|^2.$$
\end{definition}
The quantity $\sqrt{\sigma(\Phi)}$ can be understood as the minimal singular value of $(d\mu)_\Phi$. The importance of these two quantities is the following property: 
\begin{lemma}\label{lemma detector}
If $\Phi\in \mu^{-1}(0)$, then the following statements are equivalent 
 \begin{enumerate}[(1), itemsep=-2pt]
     \item $\Phi$ is irregular.
     \item The stabilizer $G_{\Phi}$ has positive dimension.
     \item $\sigma(\Phi)=0$.
     \item $P(\Phi)=0$.
 \end{enumerate}
\end{lemma}

\noindent\emph{Proof}. Let's first prove $(2)\Leftrightarrow (3)$. If the stabilizer $\dim G_{\Phi}\geqslant 1$, then its Lie algebra $\mathfrak{g}_\Phi$ is non-trivial and hence we can pick a nontrivial $\Xi\in\mathfrak{g}\otimes\mathrm{Im}\,\h$ such that $$\Gamma(\Xi)=\big|\Xi\big|\cdot\Gamma_{\Phi}\left(\frac{\Xi}{|\Xi|}\right)=0,$$
  that implies $\sigma(\Phi)=0$. For the reverse side, since $\{\Xi:|\Xi|=1\}$ is a closed subset, so if $\sigma(\Phi)=0$, the minimum 0 can be attained at some $\xi_1i+\xi_2j+\xi_3k$ with $\sum_{i=1}^3|\xi_i|^2=1$. Next, we claim that if $\mu(\Phi)=0$ then the following identity holds:
\begin{equation}\label{eq alg}\big|\Gamma_\Phi(\xi_1i+\xi_2j+\xi_3k)\big|^2=\left|\sum_{i=1}^3I_i\underline{\xi}_i(\Phi)\right|^2=\sum_{i=1}^3\big|\underline{\xi}_i(\Phi)\big|^2,\end{equation}
where $I_{1,2,3}$ are the complex structures with respect to the multiplication of $i,j,k$. Indeed, 
$$\begin{aligned}
\left|\sum_{i=1}^3I_i\underline{\xi}_i(\Phi)\right|^2&=\sum_{i=1}^3\big|\underline{\xi}_i(\Phi)\big|^2+2\sum_{i<j}\bigg\langle I_i\underline{\xi}_i(\Phi),I_j\underline{\xi}_j(\Phi)\bigg\rangle_{\mathbf{S}}\\
\end{aligned}.$$
For the cross term, notice that 
$$\begin{aligned}\bigg\langle I_1\underline{\xi}_1(\Phi),I_2\underline{\xi}_2(\Phi)\bigg\rangle_{\mathbf{S}}&=-\bigg\langle \underline{\xi}_1(\Phi),I_1I_2\underline{\xi}_2(\Phi)\bigg\rangle_{\mathbf{S}}=\bigg\langle \underline{\xi}_1(\Phi),I_3\underline{\xi}_2(\Phi)\bigg\rangle_{\mathbf{S}}\\
&=-\bigg\langle \Phi,I_3\underline{\xi_1}\left(\underline{\xi}_2(\Phi)\right)\bigg\rangle_{\mathbf{S}}=-\bigg\langle I_3\underline{\xi_1}\left(\underline{\xi}_2(\Phi)\right),\Phi\bigg\rangle_{\mathbf{S}}\end{aligned}$$
On the other hand,
$$\begin{aligned}\bigg\langle I_1\underline{\xi}_1(\Phi),I_2\underline{\xi}_2(\Phi)\bigg\rangle_{\mathbf{S}}=-\bigg\langle I_3\underline{\xi}_1(\Phi),\underline{\xi}_2(\Phi)\bigg\rangle_{\mathbf{S}}=\bigg\langle I_3\underline{\xi}_2\left(\underline{\xi}_1(\Phi)\right),\Phi\bigg\rangle_{\mathbf{S}}
\end{aligned}$$
Therefore, we obtained:
$$\begin{aligned}\bigg\langle I_1\underline{\xi}_1(\Phi),I_2\underline{\xi}_2(\Phi)\bigg\rangle_{\mathbf{S}}&=-\frac{1}{2}\bigg\langle I_3\underline{[\xi_1,\xi_2]}(\Phi),\Phi\bigg\rangle_{\mathbf{S}}=\bigg\langle\mu(\Phi),[\xi_1,\xi_2]k\bigg\rangle_{\mathfrak{g}}=0\end{aligned}$$
That proves the (\ref{eq alg}). Consequently, this implies that if $\sigma(\Phi)=0$ at $\xi_1i+\xi_2j+\xi_3k$, then $\underline{\xi}_i(\Phi)=0$ for $i=1,2,3$. The condition $\sum_i|\xi_i|^2=1$ implies at least one of those $\xi_i$ is nontrivial, hence $\dim\mathfrak{g}_\Phi=\dim G_\Phi\geqslant 1$. That is the equivalence between $(2)$ and $(3)$.
 
\noindent We next show $(1)\Leftrightarrow(2)$. By definition, $\Phi\in\mu^{-1}(0)$ is regular if and only if $(d\mu)_\Phi$ is surjective, which is equivalent to $\Gamma_\Phi$ is injective. By (\ref{eq alg}), an element $\Xi=\xi_1i+\xi_2j+\xi_3k$ is in  the kernel of $\Gamma_\Phi$ if and only if $\underline{\xi}_i(\Phi)=0$ for all $i=1,2,3$, that is $\xi_i\in\mathfrak{g}_\Phi$. Therefore, if $\dim G_\Phi=0$ then $\Gamma_\Phi$ is injective hence $\Phi$ is regular. If $\dim G_\Phi\geqslant 1$, then we can find a nontrivial $\Xi\in\mathrm{Im}\h\otimes\mathfrak{g}$ such that $\Gamma_\Phi(\Xi)=0$, that is to say $\Gamma_\Phi$ is not injective, thus $\Phi$ is irregular.
 
\noindent Finally, the equivalence between $(3)$ and $(4)$ follows from the fact that $\sigma(\Phi)$ is the minimum eigenvalue of $\Gamma_\Phi^*\Gamma_\Phi$. $\clubsuit$

 As we can see, both $P$ and $\sigma$ can detect the irregular part in $\mu^{-1}(0)$, but note that $P(\Phi)$ is an real algebraic function of $\Phi$. Therefore, we prefer to using $P$ in this paper. 
 \begin{remark}\label{lemma sigma}
\emph{The following quantitative relations between $P$ and $\sigma$ will be useful in the proof of Theorem \ref{thm main}.}
\begin{enumerate}[(1), itemsep=-2pt]
    \item \label{Ineq sigma}
 For any $\Phi\in\mathbf{S}$, $|\sigma(\Phi)|\lesssim|\Phi|^2$.

 \emph{This obviously holds for $|\Phi|=0$. If $|\Phi|\neq 0$, set $\hat{\Phi}=\frac{\Phi}{|\Phi|}$. Since the $G$-action is linear, $\Gamma_\Phi$ is linear on $\Phi$. For each $\Xi\in\mathrm{Im}\h\otimes\mathfrak{g}$ with $|\Xi|^2=1$, we have
$\sigma(\Phi)\leqslant|\Gamma_{\Phi}\Xi|^2=|\Phi|^2\cdot|\Gamma_{\hat{\Phi}}\Xi|^2.$
Note $|\Gamma_{\hat{\Phi}}\Xi|$ is varying on a compact set, it is therefore bounded above by some constant.} $\clubsuit$

  \item Let $d=3\dim G$. For every $R>0$ there is a constant $C_R>0$ such that
$
\sigma(\Phi)^{d}\leqslant P(\Phi)\leqslant C_R\sigma(\Phi)$
whenever $|\Phi|\leqslant R$.

\emph{To see this, let
$0\leqslant\lambda_1(\Phi)\leqslant\cdots\leqslant\lambda_d(\Phi)
$
be the eigenvalues of $\Gamma_{\Phi}^{*}\Gamma_{\Phi}$. Then
$\sigma(\Phi)=\lambda_1(\Phi)$
and
$P(\Phi)=\prod_{j=1}^{d}\lambda_j(\Phi)$.
Since $\lambda_j(\Phi)\geqslant\lambda_1(\Phi)$ for every $j$, it follows that $P(\Phi)\geqslant\sigma(\Phi)^{d}.$ If $|\Phi|\leqslant R$, then
$$
\lambda_j(\Phi)\leqslant\|\Gamma_{\Phi}\|^{2}\lesssim|\Phi|^2\leqslant R^{2},
$$
and consequently
$
P(\Phi)\lesssim \bigl(R^{2}\bigr)^{d-1}\sigma(\Phi)$.} $\clubsuit$

 \item If $\sigma(\Phi)\geqslant \sigma_0>0$ uniformly on some subset $U\subset\mathbf{S}$, then 
 $|\Xi|^2\leqslant \sigma_0^{-1}|\Gamma_\Phi\Xi|^2$ 
 for all $\Xi\in\mathfrak{g}\otimes\mathrm{Im}\,\h$.
$\clubsuit$
 \end{enumerate} 
 \end{remark}

 \subsection{Proof of Theorem \ref{thm main}}\label{sec 2.2}

We first recall some estimates from Lichnerowicz-Weitzenb\"ock formula : 
\begin{equation}\label{eq Weitzenbock}\slashed{D}_A^2\Phi=\nabla_A^*\nabla_A\Phi+\Gamma_\Phi F_A+\mathfrak{R}\Phi,\end{equation}
where $\mathfrak{R}\in\Gamma(\mathrm{End}(\mathfrak{S}))$ is a bounded $0^{\text{th}}$-order operator determined by the Riemannian curvature of the background metric on $M$ and the curvature $F_B$ of the connection $B$ \cite{walpuski2021compactness, haydys2015compactness}.  

\begin{lemma}[\cite{walpuski2021compactness, haydys2015compactness}]\label{lemma priori}If $(A_n,\Phi_n,\epsilon_n)$ is a sequence of solutions of (\ref{eq bSW}), then the following estimates hold:
 \begin{enumerate}[(1), itemsep=-2pt]
     \item $\|\nabla_{A_n}\Phi_n\|_{L^2}=O(1).$
     \item $\epsilon_n^{-1}\|\mu(\Phi_n)\|_{L^2}=O(1)$.
     \item $\|\Phi_n\|_{L^\infty}=O(1)$.
 \end{enumerate}
 \end{lemma}
 \noindent\emph{Proof}. Combine the Linchnerowicz-Weitzenb\"ock formula (\ref{eq Weitzenbock}) and (\ref{eq algemu}), we have
$$0=\|\nabla_{A_n}\Phi_n\|_{L^2}^2+2\epsilon_n^{-2}\|\mu(\Phi_n)\|^2_{L^2}+\int_{M}\langle\mathfrak{R}\Phi_n,\Phi_n\rangle.$$
Since $\mathfrak{R}$ is a bounded operator, there exists a constant $C$ which only depends on the background geometry such that 
$$\|\nabla_{A_n}\Phi_n\|_{L^2}^2+\epsilon^{-2}_n\|\mu(\Phi_n)\|^2_{L^2}\leqslant C.$$
In particular, it follows that 
$\|\nabla_{A_n}\Phi_n\|_{L^2}=O(1)$ and $\epsilon_n^{-1}\|\mu(\Phi_n)\|_{L^2}=O(1)$. 
\noindent
We also have a point-wise equality:
$$\begin{aligned}&\frac{1}{2}\Delta|\Phi_n|^2+|\nabla_{A_n}\Phi_n|^2+2\epsilon_n^{-2}|\mu(\Phi_n)|^2+\langle\mathfrak{R}\Phi_n,\Phi_n\rangle_{\mathbf{S}}=0.\end{aligned}$$ It follows that $\Delta|\Phi_n|^2\lesssim |\Phi_n|^2$ and therefore
$\|\Phi_n\|_{L^\infty}=O(1)$. $\clubsuit$

The following result is essentially contained in \cite[Prop.3.2]{walpuski2021compactness}
\begin{lemma}[\cite{walpuski2021compactness}]\label{lemma hyp}
    For a solution $(A,\Phi,\epsilon)$ of (\ref{eq bSW}), if the following hypothesis \cite[Hyp. 1.22]{walpuski2021compactness} holds at $x\in M$: 
    \begin{itemize}
        \item There is a constant $r_0>0$ such that for every ball $B_s(y)\subset B_{r_0}(x)$, the following inequality holds \begin{equation}\label{ineq hyp 1.22}
\int_{B_{s/2}(y)}|F_A|^2\lesssim \int_{B_s(y)}|\Gamma_{\Phi}F_A|^2.
        \end{equation}
    \end{itemize}
    Then the Uhlenbeck regularity scale satisfies: 
\begin{equation}\label{Ineq rho}\rho_A(x)\gtrsim\min\left\{|\Phi|^{1/\alpha}(x),1\right\}\end{equation}
    for some $\alpha>0$. 
\end{lemma}

We are now ready to prove the main result. 

\noindent\emph{Proof of Theorem \ref{thm main}}. We first show that $Z$ is closed. Suppose that $x\notin Z$. By the definition of $Z$, there exist $r_0>0$, $p_0>0$, and $n_0\in\mathbb N$ such that $P(\Phi_n)\geqslant p_0$ on $B_{r_0}(x)$ for every $n\geqslant n_0$.
If $y\in B_{r_0/2}(x)$, then $B_{r_0/2}(y)\subset B_{r_0}(x).$
Consequently, $P(\Phi_n)\geqslant p_0$ on $B_{r_0/2}(y)$ for every $n\geqslant n_0$, and hence $y\notin Z$. Thus $M\setminus Z$ is open and $Z$ is closed.

\noindent We now prove $S\subset Z$. Let $x\notin Z$, and choose $r_0$, $p_0$, and $n_0$ as above. By
Lemma \ref{lemma priori} (3), there exists $R>0$ such that $|\Phi_n|\leqslant R$
on $M$ for every $n$. Remark \ref{lemma sigma} (2) therefore
implies
$p_0
\leqslant P(\Phi_n)
\leqslant C_R\sigma(\Phi_n)$
on $B_{r_0}(x)$. Hence
$$
\sigma(\Phi_n)\geqslant\sigma_0:=\frac{p_0}{C_R}>0,$$
on $B_{r_0}(x)$ for every $n\geqslant n_0$. By Remark \ref{lemma sigma} (3), for every
$\Xi\in\mathfrak g\otimes\operatorname{Im}\mathbb H$
we have
$$|\Xi|^2\leqslant\sigma_0^{-1}|\Gamma_{\Phi_n}\Xi|^2.$$
Taking $\Xi=F_{A_n}$ gives
$$|F_{A_n}|^2
\leqslant\sigma_0^{-1}|\Gamma_{\Phi_n}F_{A_n}|^2$$
on $B_{r_0}(x)$. It follows that, for every geodesic ball $B_s(y)\subset B_{r_0}(x)$, one has
\begin{equation}\label{ineq core}
\begin{aligned}
s\int_{B_{s/2}(y)}|F_{A_n}|^2
&\leqslant
s\int_{B_s(y)}|F_{A_n}|^2\leqslant
\sigma_0^{-1}
s\int_{B_s(y)}
|\Gamma_{\Phi_n}F_{A_n}|^2.
\end{aligned}
\end{equation}
Thus the hypothesis in Lemma \ref{lemma hyp} holds. Consequently, combining Remark \ref{lemma sigma} (1) we have 
$$\begin{aligned}\rho_{A_n}(y)&\gtrsim
\min\left\{|\Phi_n(y)|^{1/\alpha},1\right\}\gtrsim\min\left\{\sigma(\Phi_n)^{1/2\alpha},1\right\}\\
&\geqslant\min\left\{\sigma_0^{1/2\alpha},1\right\}:=\rho_0>0\end{aligned}$$
for every $y\in B_{\frac{r_0}{2}}(x)$. In particular,
$$
\liminf_{n\to\infty}\rho_{A_n}(x)\geqslant\rho_0>0.
$$
Therefore, $x\notin S.$ We have proved $S\subset Z.$

\noindent It remains to prove the convergence statement. Let $K\subset M\setminus Z$ be a compact subset. By the preceding argument, there exist
constants $\rho_K>0$ and $n_K\in\mathbb N$ such that
$\rho_{A_n}(x)\geqslant\rho_K$
for every $x\in K$ and every $n\geqslant n_K$. Consequently, the
curvature $F_{A_n}$ are uniformly bounded in $L^2$-norm on a fixed
neighborhood of $K$. Uhlenbeck compactness gives, after passing to a subsequence and applying gauge transformations, a connection
$A_\infty\in
W^{1,2}_{\mathrm{loc}}
\bigl(M\setminus Z\bigr)$
such that
$A_n\rightharpoonup A_\infty$
weakly in
$W^{1,2}_{\mathrm{loc}}
\bigl(M\setminus Z\bigr)$.
The elliptic estimates give a spinor $\Phi_\infty\in
W^{2,2}_{\mathrm{loc}}
\bigl(M\setminus Z;\mathfrak S\bigr)$
such that, after passing to some subsequence,
$\Phi_n\rightharpoonup\Phi_\infty$
weakly in $W^{2,2}_{\mathrm{loc}}
\bigl(M\setminus Z\bigr)$. Since in dimension three $W^{2,2}\Subset C^{0,\alpha}$
for every $0<\alpha<\frac12$, we may assume that $\Phi_n\longrightarrow\Phi_\infty$
uniformly on every compact subset of $M\setminus Z$. Passing to the
limit in $\slashed D_{A_n}\Phi_n=0$
gives $\slashed D_{A_\infty}\Phi_\infty=0.$
Moreover, the $L^2$-bound for $F_{A_n}$ on compact subsets and
$\epsilon_n\to0$ imply $\mu(\Phi_n)=\epsilon_n^2F_{A_n}
\longrightarrow0
$ in $L^2$-norm on every compact subset of $M\setminus Z$. On the other hand,
the uniform convergence of $\Phi_n$ gives $\mu(\Phi_n)\longrightarrow\mu(\Phi_\infty)$. 
Therefore, $\mu(\Phi_\infty)=0$. This completes the proof. $\clubsuit$
 
 \section{\textsc{An Example}}\label{sec 3}

In this section, we aim to construct an example of Seiberg-Witten equations such that the associated $\mathbf{S}^{reg}\cap\mu^{-1}(0)$ satisfies the condition \ref{cond(a)} and to construct a sequence of solutions which satisfies \ref{con (b)} in \S \ref{sec 1}. 

 \subsection{Harmonic Flat $\mathrm{Sp}(4,\R)$-Connections as Seiberg--Witten Monopoles} Let's first recall some facts of the complex semisimple Lie group $G^\C=\mathrm{Sp}(4,\C)$.

 Let $G^r=\mathrm{Sp}(4,\R)$ the split real form of $G^\C$ and $G^c=\mathrm{Sp}(2)$ be the compact real form. Let
 $$G=G^r\cap G^c=\mathrm{U}(2).$$
 At the level of Lie algebras, let $\mathfrak{sp}(2)=\mathfrak u(2)\oplus\mathfrak{m}$
be the orthogonal decomposition with respect to an invariant inner
product. The corresponding \emph{Cartan decomposition} \cite{knapp1996lie} of the split real
form is
\begin{equation}
\label{eq Sp4 Cartan}
\mathfrak{sp}(4,\mathbb R)
=\mathfrak u(2)\oplus i\mathfrak m,
\end{equation}
where $i$ denotes multiplication in
$\mathfrak{g}^\C=\mathfrak{sp}(4,\mathbb C)$ such that $\mathfrak{g}^\C=\mathfrak{g}^r\oplus i\mathfrak{g}^r$. Moreover, there holds the Cartan relation \cite{knapp1996lie}
$$[\mathfrak u(2),\mathfrak m]\subset\mathfrak m\,\,,\,\,
[\mathfrak m,\mathfrak m]\subset\mathfrak u(2).$$
The first relation implies that the adjoint representation of $\mathrm{U}(2)\subset\mathrm{Sp}(2)$ on $\mathfrak{sp}(2)$ can be restricted to $\mathfrak{m}$, that is $\mathfrak{m}$ is a $\mathrm{U}(2)$-module. This representation also admits an alternative description. 

View
$\operatorname{Sp}(2)=\mathrm{U}(2,\h)$ as the group of quaternionic unitary
transformations of $\mathbb H^2$.  Every element of its Lie algebra
can be written uniquely as $X+Yj$ where $ X\in\mathfrak u(2)$ and $Y\in\operatorname{Sym}^2(\mathbb{C}^2)$. Thus
$$\mathfrak m
=\left\{Yj:Y\in\operatorname{Sym}^2(\mathbb C^2)\right\}.$$
For $g\in\operatorname U(2)$ one has
$\operatorname{Ad}_g(Yj)=(gYg^{T})j$. 
Consequently, the map
\begin{equation}
\label{eq isotropy representation}
T(Yj)=Y:\mathfrak m
\longrightarrow
\operatorname{Sym}^2(\mathbb C^2),
\end{equation}
is an isomorphism of complex $\operatorname U(2)$-modules, where
$\operatorname U(2)$ acts on
$\operatorname{Sym}^2(\mathbb C^2)$ by $g\cdot Y=gYg^{T}$. The corresponding bracket becomes
$$\begin{aligned}
    [Y_1j,Y_2j]&=Y_1jY_2j-Y_2jY_1j=-Y_1\bar{Y}_2+Y_2\bar{Y}_1\\
    &=-\left(Y_1Y_2^*-Y_2Y_1^*\right):=-[\![Y_1,Y_2]\!].
\end{aligned}$$
The bracket $[\![\cdot,\cdot]\!]$ is sometimes called the \emph{Hermitian commutator}.

Let $P\to M$ be a principal $\operatorname U(2)$-bundle and let $V:=P\times_{\operatorname U(2)}\mathbb C^2$ be the associated Hermitian vector bundle of rank two.  The bundle
associated with the $\mathrm{U}(2)$-representation on $\mathfrak{m}$ is
$$P\times_{\operatorname U(2)}\mathfrak m\cong\operatorname{Sym}^2(V).
$$
Let $\slashed S\to M$ be the spin bundle. To construct the generalized Seiberg-Witten equations, we take the flavor group to be
$\operatorname{Sp}(1)\cong\operatorname{Spin}(3)$, and take the
flavor bundle, together with its fixed connection, to be  the spin bundle $\slashed{S}$ equipped with the Levi-Civita connection.
The hyperk\"ahler linear space is
\begin{equation}
\label{eq Sp4 hyperkahler representation}
\mathbf{S}=\operatorname{Hom}_{\mathbb C}
\left(\mathbb H,\,\mathbb H\otimes_{\mathbb C}\operatorname{Sym}^2(\mathbb C^2)\right)=\h\otimes_\R\mathfrak{m}.
\end{equation}
The corresponding generalized spinor bundle is therefore
\begin{equation}
\label{eq Sp4 spinor bundle}
\mathfrak S
\cong
\operatorname{Hom}_{\mathbb C}
\left(\slashed S,\,
\slashed S\otimes_{\mathbb C}\operatorname{Sym}^2(V)\right).\end{equation}

Clifford multiplication identifies
$$\operatorname{End}_{\mathbb C}(\slashed S)\cong
\mathbb C\oplus T^*_{\mathbb C}M.$$
Accordingly, every generalized spinor can be written uniquely in the form $\Psi=s\oplus\beta$,
where $s\in\Gamma\left(\mathrm{Sym}^2(V)\right)$ and $\beta\in\Omega^1\left(M;\mathrm{Sym}^2(V)\right)$. Also note that the Dirac operator computes as
$$\slashed{D}_A\Psi=d_A^*\beta\oplus (*d_A\beta+d_As),$$
and the moment map computes as
$$\mu(\Psi)=-\beta\wedge\beta^*-*[\![s,\beta]\!].$$
Therefore, the corresponding Seiberg-Witten equations read as
\begin{equation}\label{eq preSp}\left\{
\begin{aligned}
0&=d_A^*\beta,\\
0&=*d_A\beta+d_As,\\
F_A&=-\beta\wedge\beta^*-*[\![s,\beta]\!].
\end{aligned}
\right.\end{equation}
\begin{proposition}\label{Prop 2}
For a closed 3-manifold $M$, if $(A,\beta,s)$ solves the Seiberg-Witten equation (\ref{eq preSp}), then
\begin{equation}\label{eq sbeta}d_As=0\,\,\text{and}\,\,[\![s,\beta]\!]=0.\end{equation}
In particular, for every solution of (\ref{eq preSp}), forgetting $s$ yields a \textbf{harmonic flat} $\mathrm{Sp}(4,\R)$-connection\footnote{A harmonic flat $\mathrm{Sp}(4,\mathbb{R})$-connection consists of a pair $(A,\beta)$, or equivalently a connection $\nabla = \begin{pmatrix} A & i\beta \\ -i\beta^* & A^* \end{pmatrix}$ on $V \oplus V^*$, where $V = P \times_{\mathrm{U}(2)} \mathbb{C}^2$ and $\mathrm{Sym}^2(V) \cong P \times_{\mathrm{U}(2)} \mathfrak{m}$, where $A \in \mathscr{A}_{\mathrm{U}(2)}(V)$ and $\beta \in \Omega^1(M;\mathrm{Sym}^2(V))$ satisfying the Hitchin equations
\begin{equation}\label{eqhitchin}
d_A\beta = 0, \quad d_A^*\beta = 0, \quad \text{and} \quad F_A + \beta \wedge \beta^* = 0.
\end{equation}}:
$$\nabla:=\begin{pmatrix}
    A&i\beta\\-i\beta^*&A^*
\end{pmatrix}\in\mathscr{A}(V\oplus V^*).$$ Conversely, every harmonic flat $\mathrm{Sp}(4,\R)$-connection also determines a Seiberg-Witten monopole which satisfies (\ref{eq preSp}) with $s=0$. 
\end{proposition}

\noindent\emph{Proof.} Taking the $L^2$-norm of the second equation in (\ref{eq preSp}) gives
\begin{equation}
\label{eq Sp4 norm identity first}
\begin{aligned}0&=\|d_A\beta\|_{L^2}^2+\|d_As\|_{L^2}^2
+2\int_M\langle*d_A\beta,d_As\rangle.\\
\end{aligned}\end{equation}
Integration by parts and the identity $d_A^2s=F_As+sF_A^T$ give
$$
\begin{aligned}
\int_M\langle*d_A\beta,d_As\rangle&=\int_M\langle\beta,*d_Ad_As\rangle =\int_M\left\langle\beta,*\left(F_As+sF_A^T\right)\right\rangle \\
&=-\int_M\langle *[\![s,\beta]\!],F_A\rangle\\
&=\int_M\langle *[\![s,\beta]\!],\beta\wedge\beta^*\rangle
+\|[\![s,\beta]\!]\|_{L^2}^2.\end{aligned}$$
The integration term in the last row vanishes.  Indeed, in a local
oriented orthonormal frame 
$$\begin{aligned}
\left\langle
*[\![s,\beta]\!],\beta\wedge\beta^*
\right\rangle
&=
\left\langle
s,*\left(
(\beta\wedge\beta^*)\wedge\beta
+\beta\wedge(\beta\wedge\beta^*)^T
\right)
\right\rangle\\
&=
\left\langle
s,*\left(
\beta\wedge\beta^*\wedge\beta
-\beta\wedge\beta^*\wedge\beta
\right)
\right\rangle\\
&=0.
\end{aligned}$$
Therefore, we obtain
$$0=\|d_A\beta\|^2_{L^2}+\|d_As\|^2_{L^2}+2\|[s,\beta]\|_{L^2}^2.$$
Consequently, $d_As=0$ and $[\![s,\beta]\!]=0$. $\clubsuit$

By Corlette-Donaldson theorem \cite{corlette1988flat, donaldson1987twisted}, harmonic flat $\mathrm{Sp}(4,\R)$-connections can be understood as the reductive $\mathrm{Sp}(4,\R)$-representations of the fundamental group $\pi_1(M)$. Therefore, the $s=0$ part in the moduli space of solutions of (\ref{eq preSp}) can be identified as the $\mathrm{Sp}(4,\R)$-\emph{character variety} \cite{garcia2013higgs} of $M$, 
$$\mathscr{X}_{\mathrm{Sp}(4,\R)}(M):=\frac{\mathrm{Hom}^{\text{red}}(\pi_1(M),\mathrm{Sp}(4,\R))}{\mathrm{Sp}(4,\R)}.$$
 
 \subsection{The Description of the HyperK\"ahler Reduction}

We will now classify the orbit-types in $\mu^{-1}(0)\subset \mathbf{S}$ with $\mathbf{S}$ defined in (\ref{eq Sp4 hyperkahler representation}). In this subsection, we will prefer to write 
$\mathbf{S}=\mathfrak{m}\otimes_\R\h$. 
For an element 
$$\Phi=x_0+x_1i+x_2j+x_3k\in\mathbf{S},$$ denote the moment map associated to $\mathrm{U}(2)$-action by
$$\mu=\mu_1i+\mu_2j+\mu_3k,$$
it computes as 
$$\begin{aligned}
\mu_1(\Phi)&=[x_0,x_1]+[x_2,x_3],\\
\mu_2(\Phi)&=[x_0,x_2]+[x_3,x_1],\\
\mu_3(\Phi)&=[x_0,x_3]+[x_1,x_2].
\end{aligned}$$
Here, the bracket $[\cdot,\cdot]$ is the Lie bracket in $\mathfrak{m}\subset\mathfrak{sp}(2)$. Recall that if we identify $x_a\in\mathfrak{m}$ with a symmetric matrix $X_a\in \mathrm{Sym}^2(\C^2)$, then 
the bracket $[x_a,x_b]$ corresponds to 
$-[\![X_a,X_b]\!]=-X_aX_b^*+X_bX_a^*$. 

\begin{lemma}
    $\mu(\Phi)=0$ if and only if $[x_a,x_b]=0$ for all $a,b$. That is to say $\mu^{-1}(0)$ is the space of commuting quadruples in $\mathfrak{m}$, or the Hermitian commuting quadruples in $\mathrm{Sym}^2(\C^2)$.
\end{lemma}
\noindent\emph{Proof}. We claim that 
$$|\mu(\Phi)|^2=\sum_{a=1}^3|\mu_a(\Phi)|^2=\sum_{a<b}\big|[x_a,x_b]\big|^2.$$
Indeed, we need to show that 
$$2\bigg(\langle[x_0,x_1],[x_2,x_3]\rangle_{\mathfrak{u}(2)}+\langle[x_0,x_2],[x_3,x_1]\rangle_{\mathfrak{u}(2)}+\langle[x_0,x_3],[x_1,x_2]\rangle_{\mathfrak{u}(2)}\bigg)=0.$$
This follows immediately from the invariance of the inner product and the Jacobi identity. $\clubsuit$

We next recall some notions in Lie theory \cite{knapp1996lie}. 
    A subspace $\mathfrak{a}\subset\mathfrak{m}$ is called a \emph{maximal Abelian subpace} if $[\mathfrak{a},\mathfrak{a}]=0$ and 
$$\{y\in\mathfrak m| \forall a\in\mathfrak a, [y,a]=0\}
=\mathfrak a.$$
 The \emph{restricted Weyl group} associated to $\mathfrak{a}$ is defined by 
 $$\begin{aligned}
 W&:=\frac{N_{\mathrm{U}(2)}(\mathfrak{a})}{Z_{\mathrm{U}}(\mathfrak{a})}    :=\frac{\{g\in\mathrm{U}(2)|g\cdot\mathfrak{a}=\mathfrak{a}\}}{\{g\in\mathrm{U}(2)|\forall X\in\mathfrak{a},\,g\cdot X=X\}}.
 \end{aligned}$$
 One shall compare the notion of maximal Abelian subspace with the Cartan subalgebra, and the group $W$ should be compared with the notion of  Weyl group \cite{knapp1996lie}. 
\begin{lemma}\label{lemma zero set Cartan section}
    The subspace
    $$\mathfrak{a}:=\left\{\begin{pmatrix}r_1&0\\0&r_2\end{pmatrix}\bigg| r_1,r_2\in\R\right\}\cong\R^2$$
    is a maximal Abelian subspace of $\mathfrak{m}\cong\mathrm{Sym}^2(\C^2)$. Moreover, every point in $\mu^{-1}(0)$ is $\mathrm{U}(2)$-conjugate to a point in $\h\otimes_\R\mathfrak{a}$. Consequently, $\mu^{-1}(0)/\mathrm{U}(2)=\big(\h\otimes_\R\mathfrak{a}\big)/W$. 
\end{lemma}
\noindent\emph{Proof}. $[\mathfrak{a},\mathfrak{a}]=0$ is obvious. If $y=\begin{pmatrix}
    a&b\\b&c
\end{pmatrix}\in\mathrm{Sym}^2(\C^2)=\mathfrak{m}$ is an element such that $[\![y,a]\!]=0$ for all $a\in\mathfrak{a}$, then we have
 $$\begin{pmatrix}
     ar_1&br_2\\br_1&cr_2
 \end{pmatrix}=\begin{pmatrix}
     \bar{a}r_1&\bar{b}r_1\\ \bar{b}r_2&\bar{c}r_2
 \end{pmatrix}$$
By letting $r_1,r_2=0$ respectively, we deduce that $b=0$ and $a,c\in\mathbb{R}$, hence $\mathfrak{a}$ is maximal Abelian.

\noindent We now prove the second statement. If we write $\Phi\in\mu^{-1}(0)$ as $X_0+X_1i+X_2j+X_3k$ with $X_\alpha\in\mathrm{Sym}^2(\C)$, then those $X_\alpha$'s are Hermitian commuting with each other, that is $X_\alpha X_\beta^*=X_\beta X_\alpha^*$, hence by a simultaneous version of Autonne-Takagi decomposition (see Lemma \ref{lem simultaneous Takagi}), we can find a common $g\in\mathrm{U}(2)$ such that $gX_\alpha g^T$ is real diagonal for all $\alpha=0,1,2,3$. $\clubsuit$

To classify the orbit-types in $\mu^{-1}(0)$, Lemma \ref{lemma zero set Cartan section} allows us to restrict the argument in $\h\otimes_\R\mathfrak{a}\subset\mu^{-1}(0)$. We will denote by $(q_1,q_2)$ an element in $\h\otimes_\R\mathfrak{a}\cong\h^2$. 
\begin{proposition}\label{thm Sp4 orbit types}
    The orbit-types in $\mu^{-1}(0)$ are classified in the following table: 
    
    \begin{center}
    \begin{tabular}{c|c}
    $(q_1,q_2)$ & the Stabilizer  \\ \hline
    $q_1,q_2\neq 0$,$q_1\neq \pm q_2$ & $\Z_2\times\Z_2$ \\ \hline
    One of the $q_1,q_2$ is $0$ while the other is not & $\mathrm{U}(1)\times\Z_2$ \\ \hline
    $q_1=\pm q_2\neq 0$ & $\mathrm{O}(2)$ \\ \hline
    $q_1=q_2=0$ & $\mathrm{U}(2)$\\
\end{tabular}
    \end{center}
\end{proposition}
\noindent\emph{Proof}. For an element in $\h\otimes_\R\mathfrak{a}$, we write it as
 $$\begin{pmatrix}
     q_1& 0\\0&q_2
\end{pmatrix}:=D_0+D_1i+D_2j+D_3k, \,\,D_\alpha=\begin{pmatrix}
     r_{\alpha} &0\\0&s_{\alpha}
 \end{pmatrix}.$$
 The stabilizer consists of the matrices $g\in\operatorname
U(2)$ satisfying $gD_\alpha g^T=D_\alpha$
for $\alpha=0,1,2,3$, or equivalently, $gD_\alpha=D_\alpha\bar{g}$. Writing
$g=\begin{pmatrix}
    u &x \\y& v
\end{pmatrix}$ we obtain
$$\begin{aligned}
    r_\alpha\mathrm{Im}u&=0, \,\, s_\alpha\mathrm{Im}v=0\\
    (r_\alpha-s_\alpha)\mathrm{Re}x&=0,\,\, (r_\alpha+s_\alpha)\mathrm{Im}x=0\\
    (r_\alpha-s_\alpha)\mathrm{Re}y&=0,\,\,(r_\alpha+s_\alpha)\mathrm{Im}y=0.
\end{aligned}$$
Consider the following cases:
\begin{enumerate}[(1), itemsep=-2pt]
    \item If $q_1\neq \pm q_2$ and $q_1,q_2\neq 0$, then $x=y=0$ and $u,v\in\mathbb{R}$. In this case the stabilizer is isomorphic to $\mathbb{Z}_2\times\mathbb{Z}_2$;
    \item If $q_1=0\neq q_2$, then $v\in\mathbb{R}$ and $x=y=0$, being unitary forces $g$ to have the form $\begin{pmatrix}e^{i\theta}&0\\0&\pm1\end{pmatrix}$, thus the stabilizer is isomorphic to $\mathrm{U}(1)\times \mathbb{Z}_2$. The result is the same for $q_2=0\neq q_1$;
  \item If $q_1=q_2\neq 0$, then $u,v,x,y\in\mathbb{R}$ and the stabilizer is exactly $\mathrm{O}(2)$. Similarly, if $q_1=-q_2\neq 0$, then $u,v\in\mathbb{R}$ and $x,y$ are purely imaginary, hence the stabilizer is also isomorphic to $\mathrm{O}(2)$;
  \item If $q_1=q_2=0$, then stabilizer is just the whole Lie group $\mathrm{U}(2)$. $\clubsuit$
\end{enumerate}

The next result describes the hyperK\"ahler reduction $\mathbf{S}/\!\!/\!\!/\mathrm{U}(2)=\mu^{-1}(0)/\mathrm{U}(2)$. 

 \begin{proposition}\label{prop hypred}
     The group $W$ is isomorphic to the dihedral group $D_4=S_2\ltimes(\Z_2\oplus\Z_2)$. Consequently, the inclusion
$\mathbb H\otimes_{\mathbb R}\mathfrak a\hookrightarrow\mu^{-1}(0)$
induces a natural homeomorphism of stratified spaces 
\begin{equation}\label{eq hypred}\mathbf{S}/\!\!/\!\!/\mathrm{U}(2)=(\h\otimes_\R\mathfrak{a})/W=\h^2/D_4,\end{equation}
which is the symmetric product of two $A_1$-type singular surfaces
$$\mathrm{Sym}^2(\h/\Z_2)=\frac{\h/\Z_2\times\h/Z_2}{S_2}.$$
 \end{proposition}
 \noindent\emph{Proof}. If $g\in N_{\mathrm{U}(2)}(\mathfrak a)$, then both
$g\begin{pmatrix}
    1&0\\0&0
\end{pmatrix}g^T$ and $g\begin{pmatrix}
    0&0\\0&1
\end{pmatrix}g^T$ are real diagonal rank-one matrices.
Writing these matrices in terms of the columns of $g$ shows that each
column is a vector of type $(*,0)^T$ or $(0,*)^T$ multiplied by some
$\zeta_i\in\{\pm1,\pm i\}$, and unitarity forces the types of the two
vectors to be distinct and $*=1$.  This gives
$$N_{\mathrm{U}(2)}(\mathfrak a)=\left\{
P_\tau\begin{pmatrix}\zeta_1 & 0\\0&\zeta_2\end{pmatrix}\bigg|
\tau\in S_2,\ \zeta_i\in\{\pm1,\pm i\}
\right\}.$$  Such an element fixes $\mathfrak a$ pointwise if
and only if the permutation is trivial and $\zeta_i^2=1$ for both
$i$, which gives $$Z_{\mathrm{U}(2)}(\mathfrak a)=\left\{\begin{pmatrix}\varepsilon_1&0\\0&\varepsilon_2\end{pmatrix}\bigg|
\varepsilon_i\in\{\pm1\}\right\}
\cong\mathbb Z_2\times\Z_2.$$  Passing to the quotient replaces
$\zeta_i$ by its square $\epsilon_i=\zeta_i^2\in\{\pm1\}$, and hence
gives the signed permutation action, that is $W\cong D_4$. $\clubsuit$

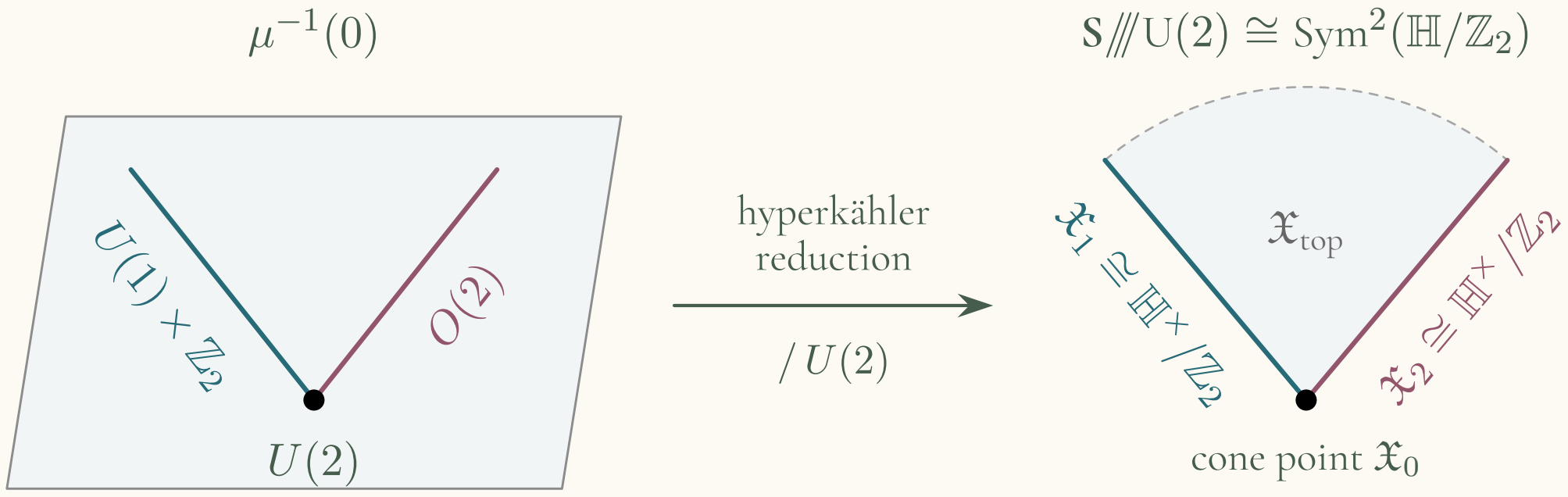
\begin{figure}[htbp]
    \centering
    \begin{tikzpicture}[
    x=1cm,y=1cm,
    line cap=round,
    line join=round,
    every node/.style={font=\normalsize},
    first stratum/.style={
        draw=stratumone,
        line width=1.15pt
    },
    second stratum/.style={
        draw=stratumtwo,
        line width=1.15pt
    },
    vertex/.style={
        circle,
        fill=black,
        inner sep=1.8pt
    }
]
\path[
    fill=planefill,
    draw=black!45,
    line width=.55pt
]
    (-2.60,-1.00) --
    ( 2.10,-1.00) --
    ( 2.60, 2.15) --
    (-2.10, 2.15) -- cycle;
\coordinate (O) at (0,-.25);
\coordinate (L) at (-1.55,1.70);
\coordinate (R) at ( 1.55,1.70);
\draw[first stratum]
    (O) -- (L)
    node[
        pos=.57,
        sloped,
        below=5pt,
        text=stratumone
    ] {$U(1)\times\mathbb Z_2$};
\draw[second stratum]
    (O) -- (R)
    node[
        pos=.57,
        sloped,
        below=5pt,
        text=stratumtwo
    ] {$O(2)$};
\node[vertex] at (O) {};
\node[below=6pt] at (O) {$U(2)$};
\node at (0,2.85) {$\mu^{-1}(0)$};
\draw[
    -{Stealth[length=3mm,width=2mm]},
    line width=.8pt
]
    (3.05,.55) -- (5.75,.55);
\node[
    align=center,
    font=\small
] at (4.40,1.17)
    {hyperk\"ahler\\[-1pt]reduction};
\node[
    below=5pt,
    font=\small
] at (4.40,.55)
    {$/{\,U(2)}$};

\coordinate (C) at (8.40,-.25);
\coordinate (A) at ($(C)+(130:2.65)$);
\coordinate (B) at ($(C)+( 50:2.65)$);
\path[fill=quotientfill]
    (C) -- (A)
    arc[
        start angle=130,
        end angle=50,
        radius=2.65
    ]
    -- cycle;
\draw[
    black!35,
    line width=.5pt,
    dash pattern=on 2pt off 2pt
]
    (A)
    arc[
        start angle=130,
        end angle=50,
        radius=2.65
    ];
\draw[first stratum]
    (C) -- (A)
    node[
        pos=.57,
        sloped,
        below=5pt,
        text=stratumone
    ]
    {$\mathfrak X_1\cong\mathbb H^{\times}/\mathbb Z_2$};
\draw[second stratum]
    (C) -- (B)
    node[
        pos=.57,
        sloped,
        below=5pt,
        text=stratumtwo
    ]
    {$\mathfrak X_2\cong\mathbb H^{\times}/\mathbb Z_2$};
\node[text=black!60] at (8.40,1.15)
    {$\mathfrak X_{\mathrm{top}}$};
\node[vertex] at (C) {};
\node[
    below=6pt,
    font=\small
] at (C)
    {cone point $\mathfrak X_0$};
\node at (8.40,2.85)
    {$\mathbf{S}/\!\!/\!\!/\mathrm{U}(2)\cong\mathrm{Sym}^2(\mathbb{H}/\mathbb{Z}_2)$};
\end{tikzpicture}
    \caption{The orbit-type stratification of the hyperK\"ahler quotient $\mathbf{S}/\!\!/\!\!/\mathrm{U}(2)$.}
    \label{fig:stratification}
\end{figure}

 Same as Proposition \ref{thm Sp4 orbit types}, we can also determine the orbit-type classification of $W$-action on $\h\otimes_\R\mathfrak{a}$, see the following table.
 
   \begin{center}
    \begin{tabular}{c|c}
    $(q_1,q_2)$ & the Stabilizer in $W$ \\ \hline
    $q_1,q_2\neq 0$,$q_1\neq \pm q_2$ & trivial \\ \hline
    One of the $q_1,q_2$ is $0$ while the other is not & $\Z_2$ \\ \hline
    $q_1=\pm q_2\neq 0$ & $\Z_2$ \\ \hline
    $q_1=q_2=0$ & $D_4$\\
\end{tabular}
    \end{center}
Therefore, the stratified space $\mathbf{S}/\!\!/\!\!/\mathrm{U}(2)$ can be written as
$$\mathbf{S}/\!\!/\!\!/\mathrm{U}(2):=\mathfrak{X}_{\mathrm{top}}
\sqcup\mathfrak{X}_{1}
\sqcup\mathfrak{X}_{2}
\sqcup\mathfrak{X}_0,$$
where
$$\begin{aligned}
\mathfrak X_{\mathrm{top}}
&=
\bigl\{[(q_1,q_2)]:q_1,q_2\neq0,\ q_1\neq\pm q_2\bigr\},\\
\mathfrak X_{1}
&=
\bigl\{[(0,q)]:q\in\mathbb H^\times\bigr\}
\cong\mathbb H^\times/\{\pm1\},\\
\mathfrak X_{2}
&=
\bigl\{[(q,q)]:q\in\mathbb H^\times\bigr\}
\cong\mathbb H^\times/\{\pm1\},\\
\mathfrak X_0&=\{[(0,0)]\}.
\end{aligned}$$
The stratification graph of $\mathbf{S}/\!\!/\!\!/\mathrm{U}(2)$ is illustrated in Figure \ref{fig:stratification}. 
\begin{remark}[The irregular locus $Z$ need not be proper]
\emph{From the classification results Proposition \ref{prop hypred}  \& \ref{thm Sp4 orbit types}, we see that the size of the irregular locus $Z$ defined in (\ref{eq Z}) can be the whole manifold $M$. Indeed, assume $b_1(M)>0$, and take $\omega$ a harmonic 1-form. Choose $V=\underline{\mathbb{C}^2}$ the trivial bundle and $A=d$ the trivial connection. For $\beta=\begin{pmatrix}
  \omega & 0\\0& 0
\end{pmatrix}$, it is clearly that $(A,n\beta,0)$ solves (\ref{eq preSp}). After renormalization, $\Phi_n=0\oplus\frac{\beta}{\|\beta\|_{L^2}}$, the stabilizer is $\U(1)\times\Z_2$ everywhere and therefore $P(\Phi_n)\equiv 0$. This means $Z=M$. On the other hand, since $F_{A}=0$, we also have $S=\varnothing$. $\clubsuit$}
\end{remark}

 \subsection{A Sequence with Curvature Concentration but Non-vanishing Spinors} 
\begin{figure}
    \centering
    \begin{tikzpicture}[
    x=1cm,y=1cm,
    line cap=round,line join=round,
    every node/.style={font=\normalsize},
    link/.style={draw=linkcolour,line width=1.2pt},
    cylinder edge/.style={draw=black!43,line width=.65pt},
    guide/.style={draw=black!42,line width=.6pt},
    first stratum/.style={draw=stratumone,line width=1.5pt},
    second stratum/.style={draw=stratumtwo,line width=1.0pt},
    trajectory/.style={draw=sequence,line width=.95pt,
        dash pattern=on 2.1pt off 2.2pt}
]

\coordinate (x) at (-1.03,.42);

\draw[guide,dash pattern=on 3pt off 3pt]
    (x) .. controls (.05,.00) and (1.40,.05) .. (2.90,.30);

\draw[link]
    (-5.95,-.48)
    .. controls (-6.40,-.10) and (-6.10,.72) .. (-5.66,.88)
    .. controls (-5.11,1.00) and (-4.99,.26) .. (-5.24,-.28)
    .. controls (-5.43,-.70) and (-5.72,-.75) .. cycle;
\draw[link]
    (-4.42,-.54)
    .. controls (-4.97,-.34) and (-4.88,.40) .. (-4.48,.76)
    .. controls (-3.99,1.12) and (-3.65,.52) .. (-3.81,-.03)
    .. controls (-3.94,-.54) and (-4.12,-.71) .. cycle;
\draw[link]
    (-3.11,-.51)
    .. controls (-3.57,-.20) and (-3.36,.60) .. (-2.96,.82)
    .. controls (-2.42,1.08) and (-2.28,.34) .. (-2.48,-.15)
    .. controls (-2.63,-.57) and (-2.82,-.75) .. cycle;
\draw[link]
    (-1.65,-.55)
    .. controls (-2.18,-.43) and (-2.22,.35) .. (-1.92,.72)
    .. controls (-1.68,1.02) and (-1.10,.82) .. (x)
    .. controls (-.94,-.05) and (-1.22,-.64) .. cycle;

\fill[white] (x) circle[radius=3.4pt];
\fill[linkcolour] (x) circle[radius=2.2pt];
\node[above right=3pt] at (x) {$x$};
\node at (-3.73,-1.10) {$S=q^{-1}(0)\times S^1$};
\node[anchor=west,font=\small] at (-.80,-.68)
    {$\rho_{A_n}(x)\longrightarrow0$};
\begin{scope}[shift={(2.90,.30)}]
    \def\R{2.65}
    \def\depth{.88}
    \def\height{4.05}

    \path[fill=cylinderfill]
        (-\R,0) -- (-\R,\height)
        arc[start angle=180,end angle=0,
            x radius=\R,y radius=\depth]
        -- (\R,0)
        arc[start angle=0,end angle=-180,
            x radius=\R,y radius=\depth] -- cycle;
    \draw[cylinder edge,dash pattern=on 2pt off 2.5pt]
        (-\R,0) arc[start angle=180,end angle=0,
            x radius=\R,y radius=\depth];
    \draw[cylinder edge] (-\R,0) -- (-\R,\height);
    \draw[cylinder edge] (\R,0) -- (\R,\height);
    \draw[cylinder edge]
        (-\R,0) arc[start angle=180,end angle=360,
            x radius=\R,y radius=\depth];
    \draw[cylinder edge,fill=white]
        (0,\height) ellipse[x radius=\R,y radius=\depth];
    \node at (0,5.40) {$\mathfrak S_x$};

    \path[fill=zerofill,draw=stratumone!40,line width=.55pt]
        (0,1.00) ellipse[x radius=2.43,y radius=.92];
    \draw[stratumone!55,line width=.75pt]
        (-2.43,1.00)
        arc[start angle=180,end angle=360,
            x radius=2.43,y radius=.92];
    \node at (1.55,2.13) {$\mu^{-1}(0)$};
    \draw[guide] (1.71,1.95) -- (1.94,1.55);

    \coordinate (O) at (0,.50);
    \coordinate (L) at (-1.75,1.55);
    \coordinate (R) at (1.75,1.55);
    \coordinate (F) at ($(O)!.68!(L)$);
    \draw[first stratum] (O) -- (L)
        node[pos=.53,sloped,below=5pt,text=stratumone,font=\small]
        {$U(1)\times\mathbb Z_2$};
    \draw[second stratum] (O) -- (R);
    \path (O) -- (R)
        node[pos=.64,sloped,above=5pt,text=stratumtwo,font=\small]
        {$O(2)$};
    \fill[black] (O) circle[radius=1.8pt];
    \node[anchor=west,font=\small] at (.14,.50) {$0\;\bigl(U(2)\bigr)$};

    \coordinate (P) at (.55,2.97);
    \draw[trajectory,-{Stealth[length=2.6mm,width=1.7mm]}]
        (P) .. controls (-.50,3.30) and (-1.30,2.25) .. (F)
        coordinate[pos=.00] (N1)
        coordinate[pos=.27] (N2)
        coordinate[pos=.49] (N3)
        coordinate[pos=.68] (N4)
        coordinate[pos=.83] (N5);
    \foreach \p in {N1,N2,N3,N4,N5}{
        \fill[white] (\p) circle[radius=2.4pt];
        \fill[sequence] (\p) circle[radius=1.7pt];
    }
    \node[anchor=west,text=sequence] at (.77,3.02) {$\Phi_n(x)$};
    \node[text=sequence,font=\small] at (-1.62,2.65)
        {$n\longrightarrow\infty$};

    \draw[stratumone!75,line width=.55pt]
        (-2.77,1.93) -- (-1.90,1.93) -- (F);
    \node[anchor=east,text=stratumone] at (-2.87,1.98)
        {$\Phi_\infty(x)\ne0$};
    \fill[white] (F) circle[radius=3.6pt];
    \fill[stratumone] (F) circle[radius=2.4pt];
\end{scope}
\end{tikzpicture}
\caption{The limit behavior of the sequence.}
    \label{fig:sequence}
\end{figure}
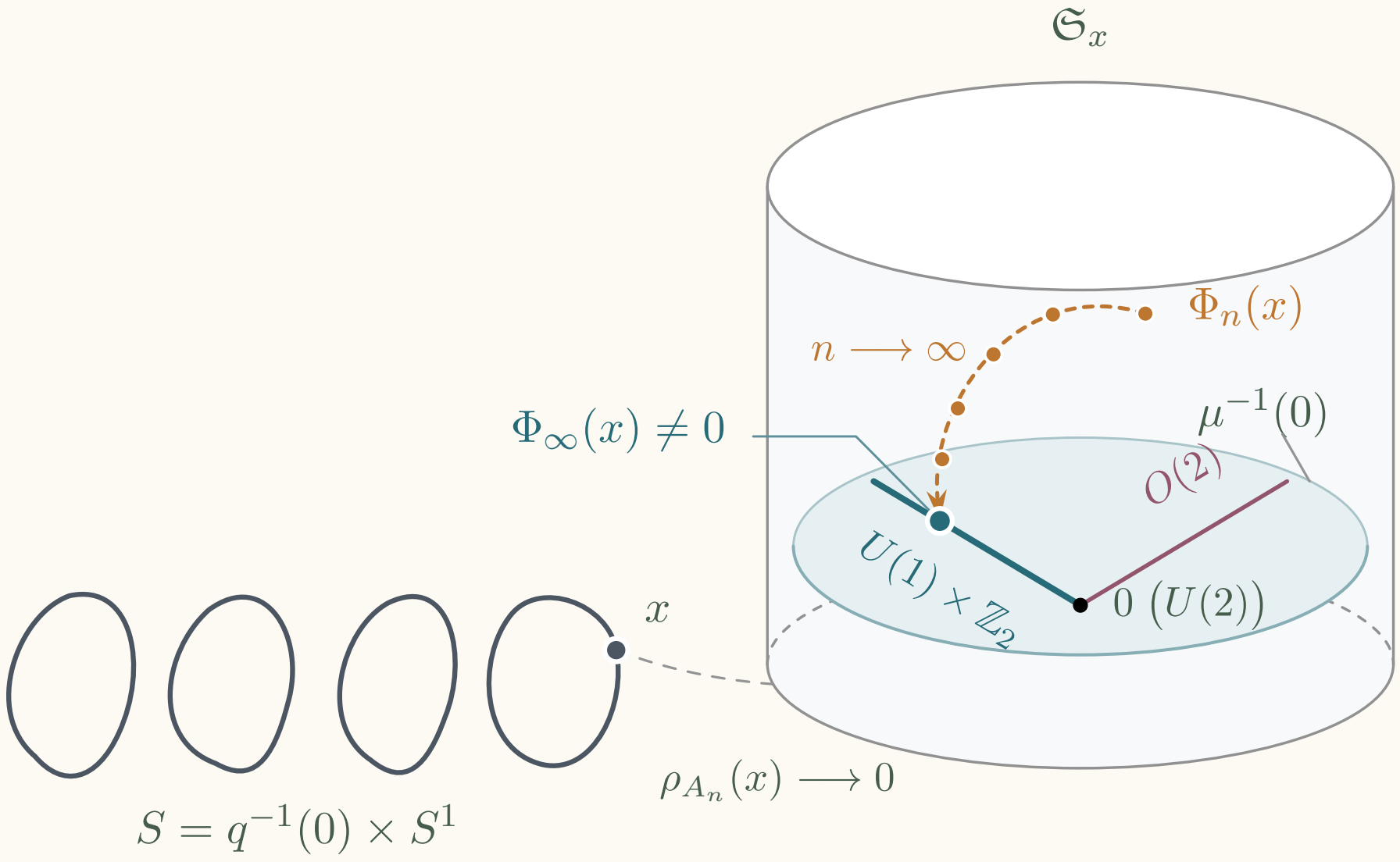

We will now assume $M=\Sigma\times S^1$, where $\Sigma$ is a genus $g\geqslant 2$ Riemann surface. In this subsection, we will construct a sequence of solution of (\ref{eq preSp}) such that the condition \ref{con (b)} holds. The idea is to construct a sequence of solutions of Hitchin's equation on a Higgs bundle over $\Sigma$ such that the curvature norm of the associated Chern connection goes to $\infty$. 
 Then pull it back to $M$ via $\pi:\Sigma\times S^1\to\Sigma$. 
 The main result can be formulated as follows: 
 \begin{proposition}
\label{prop hitchin sequence}
Let $\Sigma$ be a compact Riemann surface of genus $g\geqslant 2$ and let $0\neq q\in H^0(\Sigma,K_\Sigma^2)$ have
only simple zeros. Equip $M=\Sigma\times S^1$ with the product metric. There is a sequence
$(A_n,\Phi_n,\epsilon_n)$ of solutions of \eqref{eq preSp} with $\Phi_n=0\oplus\frac{\beta_n}{\|\beta_n\|_{L^2}}$ such that
$$
\epsilon_n=\frac{1}{\|\beta_n\|_{L^2}}\longrightarrow0,\qquad 
\inf_n\inf_M|\Phi_n|>0,
$$
and
$$
S=Z=q^{-1}(0)\times S^1,
$$
which is a link. In particular, the Uhlenbeck regularity scale degenerates along a non-empty
union of circles although $|\Phi_n|$ is uniformly bounded away from zero on all of $M$. Along these circles, the limiting spinor
belongs to the non-zero stratum with stabilizer
$\operatorname U(1)\times\mathbb Z_2$ (see Figure \ref{fig:sequence}).
\end{proposition}

 Let's start from a construction of solutions to Hitchin's equations that appeared in \cite[\S11]{hitchin1987self} and \cite[\S 4]{dumas2019asymptotics}. 

 Pick a holomorphic line bundle $L$ over $\Sigma$ such that $L^{\otimes 2}=K_\Sigma$, where $K_\Sigma$ is the canonical bundle of the Riemann surface $\Sigma$. This $L$ can be viewed as a spin structure on $\Sigma$. We define the Higgs bundle $(E,\varphi)$ to be 
 \begin{equation}\label{eq Higgs}E=L\oplus L^{-1}\,\,\text{and} \,\,\varphi_n=\begin{pmatrix}0& -n^2q\\1& 0\end{pmatrix}\in H^0(\Sigma;\mathcal{E}nd(E)\otimes K_\Sigma),\end{equation}
 where $$q\in H^0\bigg(\Sigma;\mathcal{H}om\left(L^{-1};L\right)\otimes K_\Sigma\bigg)=H^0\bigg(\Sigma;K_\Sigma^{\otimes 2}\bigg)$$
 is a holomorphic quadratic differential. The Hitchin's equation is asking for a Hermitian metric $h$ on $E$ such that
 \begin{equation}\label{eq Hitchin}
F_h+\left[\varphi,\varphi^{*,h}\right]=0,
 \end{equation}
where $F_h$ is the curvature of the associated Chern connection $\nabla^h$ on $E$, and $\varphi^{*,h}$ is the adjoint of $\varphi$ with respect to the metric $h$. The celebrated non-Abelian Hodge theory \cite{hitchin1987self} claims that $(E,\varphi)$ is a polystable Higgs bundle if and only if the Hitchin's equation (\ref{eq Hitchin}) admits a solution, which if and only if $\nabla^h+\varphi+\varphi^{*,h}$ is a harmonic flat connection. 

Clearly, the Higgs bundle $(E,\varphi_n)$ that given by (\ref{eq Higgs}) is a polystable Higgs bundle, therefore, we can find a Hermitian metric  $h_n$ which solves (\ref{eq Hitchin}) and must have the form \cite[\S 4.1]{dumas2019asymptotics}
\begin{equation}\label{eq anasatz}h_n=e^{u_n}h_0\oplus e^{-u_n}h_0^{-1},\end{equation}
where $h_0$ is a fixed Hermitian metric on $L$ and $h_0^{-1}$ denotes for the induced metric on $L^{-1}$. 

Locally, if we pick a holomorphic chart $D\subset \Sigma$, denote the local coordinates by $z=x+iy$, and choose a local holomorphic frame $e$ on $L$ such that $e^{\otimes 2}=dz$, then we can write 
$$h_n=\begin{pmatrix}H_n&0\\0&H_n^{-1}\end{pmatrix}\,\,,\varphi_n=\begin{pmatrix}0& -n^2f\\1&0\end{pmatrix}dz,$$
where $f$ is a locally-defined holomorphic function, and $H_n=e^{u_n}h_0(e,e)$. Moreover, 
$$\begin{aligned} \varphi_n^{*,h_n}&=h_n^{-1}\bar\varphi_n^Th_n\\ &=\begin{pmatrix}H_n^{-1}&0\\0&H_n\end{pmatrix}\begin{pmatrix}0&1\\-n^2\overline{f}&0\end{pmatrix}\begin{pmatrix}H_n&0\\0& H_n^{-1}\end{pmatrix}d\bar z\\ &=\begin{pmatrix}0& H_n^{-2}\\-n^2H_n^2\overline{f}&0\end{pmatrix}d\bar{z}\end{aligned}$$
and 
$$\begin{aligned} \left[\varphi,\varphi^{*,h}\right]&=\varphi\varphi^{*,h}-\varphi^{*,h}\varphi\\ &=\bigg(n^4|f|^2H_n^{2}-H_n^{-2}\bigg)\begin{pmatrix}1&0\\0&-1\end{pmatrix}dz\wedge d\bar z. \end{aligned}$$
Let $a_n$ be the Chern connection on $L$ induced by the metric $e^{u_n}h_0$. Recall that the curvature can be written as
$$F_{a_n}=\bar\partial\partial\log H_n=\frac{i}{2}\Delta\log H_n dx\wedge dy,$$
here $\Delta=\partial_x^2+\partial_y^2$.
Consequently, Hitchin's equation (\ref{eq Hitchin}) becomes 
\begin{equation}\label{eq HitchinHarmonic}
    \Delta\log H_n=4\bigg(n^4|f|^2H_n^2-H_n^{-2}\bigg).
\end{equation}
\begin{lemma}\label{lemma 3.4}
Under the local expression (\ref{eq HitchinHarmonic}) on $D$, then for any compact $K\subset D$, there holds uniformly
$$\frac{1}{n^2H_n^2}=|f|+O\left(\frac{1}{n^{2/3}}\right).$$
\end{lemma}
\emph{Proof}. Extend the metric $e^{u_n}h_0$ to $K_\Sigma^{\otimes 2}=L^{\otimes 4}$, let $|q|_{n}$ be the point-wise norm of the quadratic differential $q$ under this metric. Define 
$$w_n:=-\frac{1}{2}\log\left|n^2q\right|_n.$$
This is a smooth function defined on $\Sigma\setminus q^{-1}(0)$. Note that under the local frame that introduced above, $q=fdz^2$, therefore, 
\begin{equation}
    w_n=-\log H_n-\frac{1}{2}\log\left|n^2f\right|.\end{equation}
Comparing with (\ref{eq HitchinHarmonic}) we see that $w_n$ satisfies 
\begin{equation}\label{eq Hitchinwn}
    \Delta w_n=4n^2|f|\bigg(e^{2w_n}-e^{-2w_n}\bigg).
\end{equation}
Note that $w_n>0$. In fact, $w_n$ attains its minimum on $\Sigma\setminus q^{-1}(0)$. If it is negative, then (\ref{eq Hitchinwn}) implies $\Delta w_n<0$ which contradicts with the fact that the Laplacian at the minimum is non-negative. Therefore, $\Delta w_n>0$ which means $w_n$ is subharmonic, hence $$T_n:=\frac{1}{n^2H_n^2}=e^{2w_n+\log|f|}$$ is also subharmonic. Moreover, $w_n>0$ implies $T_n>|f|$, hence
$$0<T_n-|f|\leqslant T_n-\frac{|f|^2}{T_n}.$$
Note that Hitchin's equation gives 
$$F_{a_n}=2in^2\left(\frac{|f|^2}{T_n}-T_n\right)dx\wedge dy,$$
it follows that
$$\begin{aligned}
\int_D\bigg|T_n-|f|\bigg|dx\wedge dy&\leqslant\int_D\left(T_n-\frac{|f|^2}{T_n}\right)dx\wedge dy\\
 &\leqslant \frac{i}{2n^2}\int_{\Sigma}F_{a_n}=\frac{\pi(g-1)}{n^2}.
\end{aligned}$$
The last equality follows from the Chern-Weil theory
$$\frac{i}{2\pi}\int_{\Sigma}F_{a_n}=\deg L=g-1 .$$
Choose a compact $K\subset D$, there is some $r_0>0$, such that for all $0<r<r_0$, $D_r(z)\subset D$ for every $z\in K$. Since $|f|$ is locally Lipschitz, there is a constant $C>0$ independent from $z,r$ and $n$ such that
$$\big||f|(z)-|f|(\zeta)\big|\leqslant Cr$$
for $z\in K$, $\zeta\in D_r(z)$. Apply the mean-value inequality for subharmonic function $T_n$, we obtain
$$\begin{aligned}
    0<T_n(z)-|f|(z)&\leqslant \frac{1}{\pi r^2}\int_{D_r(z)}\bigg(T_n(\zeta)-|f|(z)\bigg)dx\wedge dy\\
    &\leqslant\frac{1}{\pi r^2}\int_{D_r(z)}\bigg|T_n(\zeta)-|f|(\zeta)\bigg|dx\wedge dy+\frac{1}{\pi r^2}\int_{D_r(z)}\bigg||f|(\zeta)-|f|(z)\bigg|dx\wedge dy\\
    &\leqslant\frac{(g-1)}{n^2r^2}+Cr.
\end{aligned}$$
Taking $r=r_0n^{-2/3}$ yields
$$\bigg|T_n(z)-|f|(z)\bigg|\leqslant \frac{C+(g-1)}{n^{2/3}}.$$
In particular $C+4(g-1)$ is independent from $z$, therefore,
$$T_n=\frac{1}{n^2H_n^2}=|f|+O\left(\frac{1}{n^{2/3}}\right)$$
uniformly on $K$. $\clubsuit$

Denote $$I_n=e^{u_n/2}: (L,e^{u_n}h_0)\longrightarrow (L,h_0).$$
This can be viewed as an isometry between Hermitian bundles. From now on, we will regard $h_0$ as a fixed background Hermitian metric on $L$, and all the norms are defined via $h_0$. 

\begin{lemma}\label{lemma 3.5}
    For any $p\in q^{-1}(0)$, and fixed $R>0$, let $a_n$ be the Chern connection on $L$ that arises from (\ref{eq Hitchin}). Then 
    $$\lim_{n\to\infty}\int_{B_R(p)}|F_{a_n}|^2\to\infty.$$
\end{lemma}

\noindent\emph{Proof}.
By (\ref{eq Hitchinwn}), we have
$$\begin{aligned}
2\pi(g-1)&=\int_\Sigma iF_{a_n}=\int_{\Sigma}2n^2\bigg(e^{2w_n}-e^{-2w_n}\bigg)|f|dx\wedge dy\\
&\gtrsim 8n^2\int_\Sigma w_n\cdot\omega,
\end{aligned}$$
where $\omega=|f|dx\wedge dy$ is a globally defined 2-form. Hence we obtained
\begin{equation}\label{eq 26}
    \int_\Sigma w_n\cdot\omega\lesssim \frac{\pi(g-1)}{4n^2}.
\end{equation}
Now, we pick a zero $p\in q^{-1}(0)$ of order $m$. For a sufficiently small disk $D$ centered at $p$, we assume $D$ contains no other zeros. Therefore, we can write $f(z)=z^mf_0(z)$ on $D$.  Pick a cut-off function $\chi\in C^\infty_c(D)$ such that it is identically $1$ near $p$. Integration by parts we obtained:
$$
\begin{aligned} i\int_D\chi\cdot  F_{a_n}&=i\int_D\chi\cdot\bar\partial\partial \log H_n =-\frac{1}{2}\int_D\chi\cdot\Delta\big(\log H_n\big)dx\wedge dy\\ &=-\frac{1}{2}\int_D\big(\log H_n\big)\Delta\chi dx\wedge dy\\ &=\frac{1}{4}\int_D\log|f|\Delta\chi\cdot dx\wedge dy+\frac{1}{2}\int_D\Big(w_n\Delta \chi\Big) dx\wedge dy\\ &= \frac{1}{4}\int_D\bigg(m\log|z|+\log|f_0(z)|\bigg)\Delta\chi\cdot dx\wedge dy+\frac{1}{2}\int_D\Big(w_n\Delta \chi\Big) dx\wedge dy\\ &=\frac{\pi m}{2}+\frac{1}{2}\int_D\Big(w_n\Delta \chi\Big) dx\wedge dy.\end{aligned}
$$
Here we used $\Delta\log|z|=2\pi\delta_0$ and the harmonicity
of $\log|f_0|$. Notice that $\Delta\chi$ only supports away from $p$, therefore, (\ref{eq 26}) gives 
$$\left|i\int_D\chi F_{a_n}-\frac{\pi m}{2}\right|
\leqslant\frac{1}{2}\left\|\frac{\Delta\chi}{|f|}\right\|_{L^\infty(\operatorname{supp}\Delta\chi)}
\int_Dw_n\,\omega
=O_\chi\Big(n^{-2}\Big).$$
Now, for any $r<R$ such that $B_r(p)\subset D\cap B_R(p)$, for any cut-off function $\chi_r\in C^\infty_c(B_r)$ which is identically 1 near a small neighborhood of $p$, there holds
$$\lim_{n\to\infty}i\int_{B_r(x)}\chi_r\cdot F_{a_n}=\frac{\pi m}{2}.$$
By Cauchy-Schwartz inequality,
$$\begin{aligned}\left|i\int_{B_r(p)} \chi_r\cdot F_{a_n}\right|^2&\leqslant\left(\int_{B_r(p)}\chi_r^2\right)\left(\int_{B_r(p)}|F_{a_n}|^2\right)\\ &\lesssim\mathrm{Area}(B_r(p))\int_{B_r(p)}|F_{a_n}|^2 \end{aligned}.$$
Therefore,
$$\begin{aligned}\liminf_{n\to\infty}\int_{B_R(p)}|F_{a_n}|^2&\geqslant\liminf_{n\to\infty}\int_{B_r(p)}|F_{a_n}|^2\\
&\gtrsim\frac{1}{\mathrm{Area}(B_r(p))}\lim_{n\to\infty}i\int_{B_r(p)}\chi_r\cdot F_{a_n}\\ &\gtrsim \frac{1}{\mathrm{Area}(B_r(p))}\stackrel{r\to0}\longrightarrow\infty . \end{aligned}$$
Thus, this lemma is proved. $\clubsuit$

With the notations above, denote $b_n$ to be the $(12)$-th entry of $i\bigg(\varphi_n+\varphi^{*,h_n}\bigg)$, i.e. the $L^{\otimes 2}$-component of $\mathrm{End}(L\oplus L^{-1})$, we claim:
\begin{lemma}\label{lemma 3.6}
Let $\omega=|f|dx\wedge dy$ be the 2-form defined in proof of Lemma \ref{lemma 3.5}.  For $\tilde{b}_n:=I_n^{\otimes 2}b_n=e^{u_n}b_n$, we have
$$\lim_{n\to\infty}\frac{\left\|\tilde{b}_n\right\|_{L^2}}{n}=2\left(\int_\Sigma\omega\right)^{1/2}.$$
\end{lemma}
\emph{Proof}. Under the local expression that we used above, 
$$\tilde{b}_n=i\left(-n^2fe^{u_n} dz+H_n^{-2}e^{u_n}d\bar z\right)\otimes e^{\otimes 2}.$$
Recall that $|e|^2=h_0(e,e)=H_ne^{-u_n}$, therefore, 
$$\left|\tilde{b}_n\right|^2\mathrm{vol}_\Sigma=2\left(n^4|f|^2H_n^2+H_n^{-2}\right)dx\wedge dy\geqslant 4n^2\omega.$$
It follows that 
$$\int_\Sigma\left|\tilde{b}_n\right|^2\mathrm{vol}_\Sigma\geqslant 4n^2\int_\Sigma\omega.$$
This completes the one side of the result. For the other side, notice that the Hitchin's equation gives
$$\left|\tilde{b}_n\right|^2\mathrm{vol}_\Sigma=4n^4|f|^2H_n^2dx\wedge dy+iF_{a_n}.$$
By Lemma \ref{lemma 3.4}, 
$$n^4|f|^2H_n^2\leqslant n^2|f|,$$
we therefore have 
$$\left\|\tilde{b}_n\right\|^2_{L^2}\leqslant 4n^2\int_\Sigma\omega+2\pi(g-1).$$
This completes the proof. $\clubsuit$

\noindent\emph{Proof of Proposition \ref{prop hitchin sequence}}. Let $V=\underline{\C}\oplus \pi^*L$. Equip $L$ with the Hermitian metric $h_0$, then together with the trivial metric on $\underline{\mathbb{C}}$, $V$ is a Hermitian vector bundle.  The solutions of Hitchin's equation (\ref{eq Hitchin}) of the Higgs bundle (\ref{eq Higgs}) induce a sequence of solutions of (\ref{eq preSp}). To see this, write $d\theta$ to be the pull-back of the volume form on $S^1$. Let $h_n$ be the solutions of Hitchin's equation with the form (\ref{eq anasatz}), and let $a_n$ be the induced Chern connections on $L$ and $b_n$ the induced $L^{\otimes2}$-valued $1$-form on $\Sigma$. Define
$$\nabla_n=I_n\circ a_n\circ I_n^{-1}, \tilde{b}_n=e^{u_n}b_n.$$
Since $d\theta$ is harmonic, the pair $(A_n,0\oplus\beta_n)$ where
$$A_n=d\oplus\pi^*\nabla_n\in\mathscr{A}_{\mathrm{U}(2)}(V),\,\beta_n:=\begin{pmatrix}nd\theta&0\\0& \pi^*\tilde{b}_n\end{pmatrix}\in\Omega^1(M;\mathrm{Sym}^2(V))$$
is a solution of the Seiberg-Witten equations (\ref{eq preSp}).  The $L^2$-norm of $\beta_n$ is 
$$\|\beta_n\|^2_{L^2}=n^2\mathrm{Vol}(M)+\left\|\tilde{b}_n\right\|^2_{L^2(\Sigma)}\ell,$$where $\ell$ is the length of $S^1$. By Lemma \ref{lemma 3.6}, 
$$\begin{aligned}
|\Phi_n|^2&=\frac{|\beta_n|^2}{\|\beta_n\|^2_{L^2}}\gtrsim\left(\frac{n^2}{n^2\left(\mathrm{Vol}(M)+4\ell\int_\Sigma\omega+O(1)\right)}\right)>0.
\end{aligned}$$
This shows $\inf_{n}\inf_M|\Phi_n|>0$. We next determine the irregular locus $Z$. By Lemma \ref{lemma 3.4}, on any compact $K\subset \Sigma\setminus q^{-1}(0)$, $\tilde{b}_n/n$ converges to some multiple of $$\hat{b}_\infty:=\frac{i}{h_0(e,e)}\left(\frac{f}{\sqrt{|f|}}dz+\sqrt{|f|}d\bar z\right)\otimes e^{\otimes 2}.$$
Therefore, away from $q^{-1}(0)\times S^1$, the sequence $\beta_n/\|\beta_n\|_{L^2}$ converges to some $\begin{pmatrix}c_\infty d\theta &0\\0& \pi^*\hat{b}_\infty\end{pmatrix}$. In particular, the stabilizer is $\mathbb{Z}_2\times\mathbb{Z}_2\subset \mathrm{U}(2)$. For a point $p\in q^{-1}(0)$, Lemma \ref{lemma 3.4} also shows that $$\lim_{n\to\infty}\left|\frac{\tilde{b}_n(p)}{n}\right|=\sqrt{|f|(p)}=0.$$
Therefore, along $q^{-1}(0)\times S^1$, the sequence $\beta_n/\|\beta_n\|_{L^2}$ converges to some 1-form $\begin{pmatrix}
    c_\infty d\theta&0\\0&0
\end{pmatrix}$, whereas the stabilizer is $\mathrm{U}(1)\times\mathbb{Z}_2$, which is irregular. This proves that $Z=q^{-1}(0)\times S^1$. 

For any point $x\in q^{-1}(0)\times S^1$, Lemma \ref{lemma 3.5} implies that the energy 
$$r\|F_{A_n}\|^2_{L^2(B_r(x))}\gtrsim r^2\|F_{a_n}\|^2_{L^2(B_{r/2}(\pi(x)))}\to\infty,$$
hence $q^{-1}(0)\times S^1\subset S$. Theorem \ref{thm main} implies that $S=Z=q^{-1}(0)\times S^1$. This completes the proof. $\clubsuit$

\begin{appendices}
    \section{\textsc{Further Remarks}}

We would like to propose a stronger compactness picture regarding Theorem \ref{thm main}:
 \begin{conjecture}
    Let $(A_n,\Phi_n,\epsilon_n)$ be as in Theorem \ref{thm main}, after passing to a subsequence, there exist some
$\alpha\in(0,1)$ and
$P_\infty\in C^{0,\alpha}(M)$ such that, for every
$\beta<\alpha$,
$$P(\Phi_n)\longrightarrow P_\infty
\quad\text{in }C^{0,\beta}(M).$$
Moreover, the set $Z$ defined in (\ref{eq Z})
satisfies $Z=P_\infty^{-1}(0)$, and if  $P_\infty\not\equiv0$, then
$P_\infty^{-1}(0)$ is nowhere dense.
 \end{conjecture}

Notice that if this conjecture is true, then the irregular locus defined in (\ref{eq Z}) can be replaced by 
$$\mathcal{Z}=\left\{x\in M\bigg| \liminf_{n\to\infty}P(\Phi_n)=0\right\},$$
which is a smaller subset $\mathcal{Z}\subset Z$.  Moreover, according to the example that was constructed in \S\ref{sec 3}, we have the following conjecture for the compactness problem of the harmonic flat $\mathrm{Sp}(4,\mathbb{R})$-connections:

\begin{conjecture}\label{conj B.2}
For a sequence of harmonic flat $\mathrm{Sp}(4,\mathbb{R})$-connections $(A_n,\beta_n)$ on $M$ with $\|\beta_n\|_{L^2}\to\infty$, set $\Phi_n=0\oplus\frac{\beta_n}{\|\beta_n\|_{L^2}}$. Then
\begin{enumerate}[(i), itemsep=-2pt]
    \item $P(\Phi_n)$ converges uniformly to a H\"{o}lder continuous function $P_\infty$.
    \item let $Z=P_\infty^{-1}(0)$,  there exist a connection $A_\infty\in\mathscr{A}_h(V|_{M\setminus Z})$ and a $1$-form $b_\infty\in\Omega^1\bigl(M\setminus Z;\mathrm{Sym}^2(V)\bigr)$ satisfying
      $$\bigl(d_{A_\infty}+d_{A_\infty}^*\bigr)b_\infty=0,\quad [b_\infty\wedge b_\infty]=0,$$
such that $A_n$ converges weakly to $A_\infty$ in the $W^{1,2}_{\mathrm{loc}}(M\setminus Z)$-norm, and $\frac{\beta_n}{\|\beta_n\|_{L^2}}$ converges weakly to $b_\infty$ in the $W^{2,2}_{\mathrm{loc}}(M\setminus Z)$-norm. 
\item $b_\infty$ takes values in a rank-two real 
subbundle
$
\mathfrak a_\infty
\subset
\bigl(\operatorname{Sym}^2(V)\bigr)_{\mathbb R}\Big|_{M\setminus Z}
$
preserved by $A_\infty$.
The induced connection defines a flat Euclidean bundle
with structure group $D_4\subset \mathrm{O}(2)$. 
\end{enumerate}
\end{conjecture}

The main difficulty in proving these conjectures is to establish a uniform H\"older bound for $P(\Phi_n)$. For the 2-spinors monopoles, $P(\Phi_n)$ can be replaced by the spinor norm $|\Phi_n|$, and a technique of frequency functions that developed in \cite{haydys2015compactness, walpuski2021compactness} can provide a uniform bound on $[|\Phi_n|]_{C^{0,\alpha}}$. However, this is not applicable in here because the usual frequency function cannot control the growth of $P(\Phi_n)$. 
\end{appendices}

\begin{appendices}
    \section{\textsc{A Simultaneous Version of Autonne--Takagi Decomposition}}
In this appendix, we will introduce a simultaneous version of the Autonne--Takagi decomposition. The classical Autonne--Takagi decomposition \cite{autonne1915matrices,takagi1924algebraic} states that for a symmetric matrix $X\in\mathrm{Sym}^2(\C^2)$, there exists a $g\in\mathrm{U}(2)$ such that $gXg^T$ is real diagonal, and the diagonal elements are provided by the singular values of $X$. 

\begin{lemma}\label{lem simultaneous Takagi}
Let $X_1,X_2\in\operatorname{Sym}^2(\mathbb C^2)$ satisfy
$X_1X_2^*=X_2X_1^*$. Then there exists $g\in\operatorname U(2)$ such that $gX_1g^T$ and $gX_2g^T$ are both real diagonal matrix.
\end{lemma}

\noindent\emph{Proof.} The classical Autonne-Takagi decomposition offers a $h\in\mathrm{U}(2)$ such that $hX_1h^T=\Lambda$ is real diagonal. Let $Y=hX_2h^T$. Being Hermitian commutative implies $\Lambda Y=\bar Y \Lambda$. Write 
$$
    \Lambda=\begin{pmatrix}
        \sigma_1&0\\0&\sigma_2
    \end{pmatrix},\,Y=\begin{pmatrix}
        u& w\\w&v
    \end{pmatrix}.
$$
It follows that
$$\begin{pmatrix}
    \sigma_1 u& \sigma_1 w\\\sigma_2 w& \sigma_2v
\end{pmatrix}=\begin{pmatrix}
    \sigma_1\bar{u}& \sigma_2\bar w\\ \sigma_1\bar w& \sigma_2\bar v
\end{pmatrix}.$$
Therefore,
$$\begin{aligned}
    \sigma_1\mathrm{Im} u&=0,\,\,\sigma_2\mathrm{Im}v=0\\
(\sigma_1-\sigma_2)\mathrm{Re}w&=0,\,\,(\sigma_1+\sigma_2)\mathrm{Im}w=0.    
\end{aligned}$$
Since $\sigma_i$'s are singular values of $X$, they are non-negative, we can then discuss in cases:
\begin{itemize}[itemsep=-1pt]
    \item If $\sigma_1\neq\sigma_2$, then $w=0$ and $Y$ is already diagonal. Without of loss of generality, we assume $\sigma_2>\sigma_1\geqslant 0$, then $v\in\mathbb{R}$. It follows that $Y$ is also real diagonal.
    \item If $\sigma_1=\sigma_2>0$, then $u,v,w\in\mathbb{R}$ and $Y$ is real symmetric and commutes with $\Lambda$, we can therefore keep finding a $h'\in\mathrm{O}(2)\subset\mathrm{U}(2)$ which diagonalizes $Y,\Lambda$ simultaneously.  
    \item If $\sigma_1=\sigma_2=0$, then $X_1$ is zero, we can simply apply Autonne-Takagi decompostion for $X_2$.  $\clubsuit$
\end{itemize}

\end{appendices}

\thinrule

 \renewcommand{\refname}{\textsc{References}}
\addcontentsline{toc}{section}{\textsc{References}}
\footnotesize
\bibliographystyle{plain}
\bibliography{references.bib}
\end{document}